\documentclass[a4paper,10pt,reqno]{amsart}
\usepackage{amsfonts, amsthm, amsmath, amssymb,array,float,tikz,tikz-qtree,dsfont,mathtools}
\usepackage[colorlinks,allcolors=blue,backref]{hyperref}
\usepackage{latexsym,xspace,enumerate}
\usepackage{graphicx}
\usepackage{ulem}
\PassOptionsToPackage{unicode}{hyperref}
\PassOptionsToPackage{naturalnames}{hyperref}
\usepackage{comment} 

\usetikzlibrary{patterns}

\usepackage{subcaption}
\def \cal {\mathcal}

\def\E {\mathbb E}

\def\tilde {\widetilde}

\newtheorem{theorem}{Theorem}
\newtheorem{proposition}[theorem]{Proposition}

\newtheorem{definition}[theorem]{Definition}

\newtheorem{lemma}[theorem]{Lemma}

\newtheorem{remark}[theorem]{Remark}

\newtheorem*{thm:gf}{Theorem \ref{theo:gf}}

\begin{document}

\title[Infinite Ergodic Theory  and Use of  Perturbation.]{ Revisiting some main results of Infinite Ergodic Theory through Perturbation Theory}

\author[A. Akhavi, E. Cesaratto, F. Paccaut, P. Rotondo, B. Vall\'ee]{Ali Akhavi, Eda Cesaratto, Fr\'ed\'eric Paccaut, Pablo Rotondo and Brigitte Vall\'ee}
\maketitle
\begin{center}
\today

 \end{center}

      \begin{abstract}
      The paper studies  dynamical systems of the interval with an indifferent fixed point of regularly varying type. Such systems appear in a natural way  in Infinite Ergodic Theory as simple  instances of systems where Darling-Kac theorems apply. Then,  two important probabilistic  results --the convergence in law of the normalized information function towards a Mittag-Leffler law and the convergence in probability of the Shannon-McMillan-Breiman  ratio towards the entropy-- are obtained as applications of Darling-Kac theorems. We exhibit an alternative proof for these results  without the help of Darling-Kac theorems, via generating functions,  functional analysis and perturbation theory of operators.  We  use as a  key tool  a generating function that is  expressed in terms  of the secant transfer operator associated with the dynamical system.

\end{abstract}

 \tableofcontents

\section{Introduction}

This paper deals with particular dynamical systems of the interval $([0,1],T)$, where $T$ has two weakly expanding {\it surjective} branches,  and the point  $0$ is an indifferent  fixed point (an indifferent fixed point is  a  point where the absolute value of the derivative of $T$ equals 1).  We ask  a particular type  of contact for this indifferent point  that involves  regularly varying  functions with an index $\gamma\ge1$. Our  systems of interest, called $\cal{IRV}(\gamma)$ dynamical systems,  are  precisely  described in Definition  \ref{def:IRV}. When the  first branch is coded by the symbol $0$ and the second branch by the symbol $1$, this gives rise to  words on the alphabet $\{0, 1 \}$.
These dynamical systems  have been already  deeply studied  in several  papers  \cite{Tha1,Tha2,Aa,TZ06}  as they are main simple instances of  Infinite Ergodic Theory where the Darling-Kac theorems may be applied.  

\medskip
With any  probability measure $\mu$ on $[0,1]$, absolutely continuous with respect to  the Lebesgue measure, the $\cal{IRV}(\gamma)$ dynamical systems are $\mu$ recurrent (in the sense of Section~\ref{subsec:recurrence}). Then   the encoded trajectories contain $\mu$ almost everywhere  an infinite number of $1$'s,  and   may be decomposed into blocks $0^k1$. This defines, on a set with $\mu$ measure equal to 1,  two objects that will play a central role,

\begin{itemize}

\item[--] first,  the  waiting time  $W$ of the first symbol $1$,  its tail $q_\mu(n) =  \mu[ W> n]$,  and the  generating function $Q_\mu(v)$ of the  this  tail \footnote 
{ The framework of Infinite Ergodic Theory holds when $Q_\mu(v)$ becomes infinite  as $v \to 1^-$\, .}, 
\begin{equation} \label{Q}  Q_\mu(v) = \sum_{n \ge 1} \mu[ W> n] \, v^n \, .
         \end{equation}
                
         \item [--]   second,  another  dynamical system, the jump dynamical system, denoted by $\cal B$,  that   jumps from one block to the next one.

\end{itemize}

\medskip {\sl The results.}  
The paper deals with three main  random variables $N_k, X_k, S_k$ defined  via the prefix $w \in \Sigma^k$ that encodes the point   $x \in [0, 1]$.

\smallskip
The first variable $N_k(x) = n(w)$  is
the number of symbols  $1$'s (or the number of blocks) in  the prefix $w$. When  $p_{\mu}(w)$ denotes the $\mu$ measure of points for which the encoded trajectory begins with $w$,  the second  variable $X_k (x) =-\log p_{\mu}(w)$  is  the amount of information brought by  the prefix $w$. The  third one,  the ratio $S_k(x) = X_k(x)/N_k(x)$,  is  the amount of information brought ``per''  block.

\smallskip
Theorem \ref{theo:distribution} establishes  that the  first two sequences  $N_k$ and $X_k$ of random variables\footnote{ Notation alert: in order to avoid multi-parentheses, in the whole paper, a sequence $(u_n)_{n\in{\mathbb N}}$ will be confused with its general term $u_n$.} converge in distribution towards  random variables $N, X$ whose distribution follows a Mittag-Leffler law\footnote{Let $ \beta \in [0, 1]$. A random variable $X$ follows the distribution ${\cal M}(\beta) $ --called the normalized Mittag-Leffler distribution of order $\beta$-- if its  moment generating function satisfies
   $$
   \E[ \exp (z X ) ] = \sum_{\ell \ge 0} \frac { \Gamma(\beta +1)^\ell} {\Gamma(\beta \ell +1)} \, z^\ell \,.
 $$}
 ${\cal M}(1/ \gamma)$
 whereas  the sequence   $S_k$ of ratios converges in distribution (and thus in probability) towards a constant equal to the entropy of the jump system, which is proven to exist (a Shannon-McMillan-Breiman theorem in probability).

\medskip  As $\cal{IRV}$ systems appear as main simple  instances where basic theorems in Infinite Ergodic Theory may apply,  these results are not new.
Ergodic Infinite Theory  indeed deals with  ergodic sums $\Sigma_k[f]$ associated with an integrable function $f$ and written as
\begin{equation} \label{Sigmab}
 \Sigma_k[f](x) =  f(x) + f(Tx) + \cdots +f(T^k(x) \, ;
 \end{equation}  it  mainly studies the   convergence in law  of $\Sigma_k[f]$ (suitably normalized) as $k \to \infty$ and   provides sufficient conditions  on the Perron-Frobenius operator of  the dynamical system  that would entail  such a convergence. This is the general purpose of so-called Darling-Kac theorems that notably study the case of the ergodic sum $N_k = \Sigma_k[1_J]$ where $J$ is the interval that produces ones.
 
 \medskip
In the general case of  systems of  $\cal{IRV}$ type,  
Thaler and   Zweimüller
establish,   in \cite{TZ06} (Theorem 3.1, page 19),  the convergence of  the law  of a normalized version $N_k$ towards  a Mittag-Leffler law. This entails, with the Hopf ratio ergodic  theorem,  the convergence  in law of (normalized versions) of $\Sigma_k[f]$, for any integrable function $f$, towards  the   same law.
 In  \cite{Z1} (Theorem 8, page 1539), Zweimüller  proves  an almost sure version of the convergence of the ratios $(S_k)$ towards the entropy of the jump system. This entails (in an indirect way) the convergence  in law of  the sequence $X_k$.
 
 \smallskip
We   will compare   in Section \ref{Comp} the methods of the present paper  and  the main steps  of  papers  \cite{Z1}  and \cite{TZ06}.

\medskip
We now describe our  method and our main tools.

\medskip {\sl Generating functions.}  Here,  in the  particular case of  an $\cal {IRV}$ system,
we develop   a different  approach that extensively uses methods of analytic combinatorics, in the vein of  the book of Flajolet and Sedgewick \cite{FS}. The main tool is the trivariate  generating function $\Lambda_\mu$,
\begin{equation}\label{Lambdaintro}
  \Lambda_\mu (v,t, s ) := \sum_{w \in  \Sigma^\star }  v^{|w|} \, e^{t \, n(w)}\, p_\mu (w)^s \, .
\end{equation}
The following  three generating functions,  
 \begin{equation} \label{MNintro}
 N_\mu^{\langle \ell \rangle} (v) = \sum  \E_\mu[N_k^\ell] \,  v^k, \ \   X_\mu^{\langle \ell \rangle} (v)  =
 \sum  \E_\mu[X_k^\ell] \,  v^k,   \,  \ \ S_\mu^{\langle \ell \rangle} (v)  =
 \sum  \E_\mu[S_k^\ell] \,  v^k,  \end{equation}
are  closely related  to $\ell$-th derivatives and/or  integrals of the  generating function $\Lambda_\mu$ (See Equations \eqref{MN} and \eqref{Skell}).

\medskip
For $\cal{IRV}(\gamma)$ dynamical systems,    two key properties hold:
\begin{itemize}
         \item[$(I)$]  
         For any  probability measure $\mu$ on $[0,1]$ absolutely continuous with respect to  the Lebesgue measure,           the   sequence $ q_\mu(n) $  is $\Theta (q(n))$  where  $q(n)$  is relative to the Lebesgue measure\footnote{ \label{q} This is why, for asymptotic studies, we   limit ourselves to  the case of the Lebesgue measure and then omit the reference to $\mu$: this is the case of   Theorem \ref{theo:waitingRV}, Theorem \ref {theo:waitingRV-Q} and   Proposition \ref{SeqSV}, for instance \.}          and  $q_\mu(n)$
        is regularly varying 
   for $n \to \infty$ (Theorem \ref{theo:waitingRV}).   This property already appears   in Aaronson's works,   and we recall its proof and some of its  extensions for sake of completeness. 

\medskip   
    \item[$(II)$] The jump system  $\cal B$  belongs to the Good Class, described  in  Definition \ref{def:goodclass} (Theorem \ref{theo:goodclass}), and its secant transfer operator notably admits a spectral gap in the space of functions of class ${\mathcal C}^1([0,1]^2)$.  This is a new property which implies the $\psi$-mixing property, that usually appears  in Infinite Ergodic Theory (See Section \ref{Comp}).

         \end{itemize}

     \medskip
         {\sl Transfer operators of the jump system $\cal B$.} The alphabet of the jump system  $\cal B$ gathers all the possible jump--prefixes $ \{0^k 1\mid k \ge 0 \}$. It is in bijection with the set $\mathbb N$ of  their possible lengths;   the inverse branches  of the system are denoted by $(g_m)_{m \ge 1}$, and they are surjective.
         The  weighted secant transfer  operator of the  jump system,
\begin{equation} \label{Gvintro}
{\mathbb G}_{v, t, s}[F](x, y)  = e^t \sum_{m\ge 1} v^m \left| \frac  {g_m (x) -g_m(y)} {x-y}\right|^s  F(g_m(x), g_m(y))\, ,
\end{equation}  
is one of the main tools of the paper. It is indeed  useful, because it ``generates"  the measures  $p_\mu(w)$. When the jump system  belongs to the Good Class,  its  weighted secant transfer operator has dominant spectral properties  for $v\le 1$, which   give rise to an invariant probability measure $\nu$  with a finite positive entropy ${\cal E}_\nu(\cal B)$.

\medskip
{\sl The five steps. }
In order to prove the final results summarized in Theorem~\ref{theo:distribution}, we  perform five main steps.  The Steps (4) and (5) deal with  classical  methods (Abelian-Tauberian Theorems and methods of moments) that are also  usually used  in the framework  of Infinite Ergodic Theory. The originality of our approach lies  on the first three steps that  are based on the dynamical analysis method (made more precise in the next paragraph):  
    \begin{itemize}
  
  \smallskip
\item[$(1)$] In Theorem \ref{TriA},   the generating function $\Lambda_\mu(v, t, s)$  defined in Eqn  \eqref{Lambdaintro}  is expressed in terms of  the tail  $q(n)$ of the waiting time
$W$ defined in Eqn \eqref{Q} and of the quasi-inverse $(I-{\mathbb G}_{v, t, s})^{-1}$
of the  weighted transfer  operator defined in Eqn \eqref{Gvintro}.

 \smallskip
\item[$(2)$] For $\cal{IRV}(\gamma)$ systems, Property $(II)$ entails that the jump system $\cal B$ belongs to  the Good Class. This class   is  deeply studied in  \cite{CeVa} and  it is proven there
  that   the operator $\mathbb G_{1, 0, 1}$   fullfills (on a convenient functional space) nice dominant spectral properties. As  it is proved that the operator $\mathbb G_{v, t, s}$  is obtained as a perturbation of  the operator $ \mathbb G_{1, 0, 1}$  when  $(v, t, s)$ is close to $(1^-, 0, 1)$,  dominant  spectral properties of $\mathbb G_{1, 0, 1}$  are extended  to those of the  operator $\mathbb G_{v, t, s}$ via perturbation theory.

  \smallskip
\item[$(3)$]  
Taking derivatives and/or integrals of  the quasi-inverse $(I-{\mathbb G}_{v,t,  s})^{-1}$  (see \eqref{MNintro} and thus of the function $\Lambda_\mu$ for $0\le v<1$),
and using  the fact that  the operator   ${\mathbb G}_{v, t, s}$ for $v \to 1^-$ admits itself dominant spectral properties,
we describe  in Theorem~\ref{theo:gf} the behaviour  (when $v\to 1^-$) of the three generating functions  defined in Eqn \eqref{MNintro}
\vskip 0.1 cm
 \centerline{$N_\mu^{\langle \ell \rangle} (v),  \quad X_\mu^{\langle \ell \rangle} (v), \quad S_\mu^{\langle \ell \rangle} (v)\, ,  $}
\vskip 0.1 cm
\noindent
 in terms of the generating function  $(1-v) Q_\mu (v)$ defined in Eqn \eqref{Q}. This is the key theorem\footnote{We obtain the same expression for $N_\mu^{\langle \ell \rangle} (v)$  as in \cite{TZ06}. }.

 \smallskip
 \item[$(4)$]  With  Abelian Theorems and Property $(I)$, we prove that $(1-v) Q(v)$  (defined in Eqn \eqref{Q})  is regularly varying  at $v = 1$. With  Tauberian Theorems,  together with  Step (3),  we obtain in Theorem \ref{theo:moments}, and  for any $\ell$,  the asymptotic behaviour  (as $k \to \infty$) of
 \vskip 0.1 cm \centerline {$ \E_\mu[N_k^\ell],  \  \E_\mu [X_k^\ell],   \ \E_\mu [S_k^\ell] .$}  
 \vskip 0.1 cm

  \smallskip
  \item[$(5)$] We conclude with the method of moments and obtain the asymptotic distribution of variables $N_k, X_k, S_k$ (Theorem~\ref{theo:distribution}).
  
  \end{itemize}

 \medskip
{\sl Dynamical analysis.}
The first three steps of our  analysis are based on  the {\it dynamical analysis method}. This method  mixes  analytic combinatorics tools  and dynamical systems tools, together with functional analysis;  the weighted (secant)  transfer operator $\mathbb G_{v, t, s}$  is used as a generating operator which itself generates   the fundamental probabilities $p(w)$ of the dynamical system. This  method  was designed by Vallée and was  already widely used  in the analysis of  Euclidean algorithms  (\cite{BaVa}, \cite{VaEuc}, and \cite{Vabin}), in arithmetical studies (\cite{CeVa1})  or in contexts of information theory (see \cite{Vadyn} and \cite{les3}). Here, we  start with
the operator $\mathbb G_{1, 0, 1}$, that is proven to  have dominant spectral properties, and, performing  a perturbation with a triple $(v, t, s)$ close to $(1^-, 0, 1)$, we obtain the operator $\mathbb G_{v, t, s}$,   that thus  admits itself dominant spectral properties.

\medskip {\sl Plan of the paper. }
Section \ref{sec:DS} describes, in Definition \ref{def:IRV},  the dynamical systems of interest, called  the $\cal{IRV}$ systems. Then, it  states, for a $\cal{IRV}$ system,  the properties   of the tail of its waiting time $q(n)$ (it is regularly varying, Theorem~\ref{theo:waitingRV}) and  its jump system (it belongs to the Good Class, Theorem~\ref{theo:goodclass}). Section \ref{sec:goodclass} provides proofs for  the two results  previously stated. Section \ref{sec:outline}  outlines our method and states the main theorem on generating functions  (Theorem~\ref{theo:gf}).   We also  describe  Steps (4) and (5)   that derive estimates of moments and convergences in distribution, results  that are already used in classical methods.

Section \ref{sec:dynana} presents  the main tools of dynamical analysis, the trivariate gf $\Lambda_\mu$, and exhibits  its alternative expression in terms of the quasi-inverse of the weighted transfer operator $(I-{\mathbb G}_{v,t,  s})^{-1}$. It describes the fine spectral properties of  $\mathbb G_{1, 0, 1}$,  together with their extensions to $\mathbb G_{v, t, s}$  that are made possible via perturbation theory.
In Section \ref{sec:proof}, the main theorem --Theorem \ref{theo:gf} on the generating functions $N_\mu^{\langle \ell \rangle} (v)$, $X_\mu^{\langle \ell \rangle} (v)$, $S_\mu^{\langle \ell \rangle} (v)$-- is proved.   The last Section \ref{Comp}  compares the present work with classical approaches in Infinite Ergodic Theory.

\section{Dynamical systems of the interval}\label{sec:DS}

The present section  describes the main objects of interest:  general dynamical systems in   Definition \ref {def:ds} with their coding properties. After recalling the notion of regularly varying functions in Definition \ref{def:SV}, we then present  in Definition \ref{def:IRV} the class of systems, called $\cal{IRV}$ systems,   that will be studied  in the paper, with their first properties. These systems are  proven to be  recurrent in Section \ref{subsec:recurrence}, which  leads to the notions  of waiting time and jump system. We will be interested  in jump systems that belong to a particular class of systems, the Good Class, that is defined  in Definition \ref{def:goodclass}.
We  state the two main properties  that are fulfilled by $\cal{IRV}$ systems --Theorem \ref{theo:waitingRV} about waiting time, and Theorem \ref{theo:goodclass} about jump systems--. These results will be proved in the next section.

\subsection{A class of dynamical systems of the interval}
\begin{definition}   \label{def:ds}{\rm [(Measured) dynamical system.]}  
  A dynamical system $\cal S = (\cal I, T)$  is defined
     by four elements:
   \begin{itemize}
  \item[$(a)$]  An  alphabet $\Sigma$  (at most)  denumerable.
    \item[$(b)$]  A  {topological } partition $({\cal I}_w)_{w \in \Sigma}$   of the unit interval ${\cal I}= [0, 1]$, namely a family of  disjoint open intervals  $({\cal I}_w)_{w \in \Sigma}$
                whose closures $\overline{{\cal I}_w}$  cover the  interval $\cal I$.
               \item[$(c)$]  A coding  map  $\sigma$
          which is constant and equal to $w$ on each ${\cal I}_w$.  
     \item[$(d)$] A  map $T$ defined on  the union  of open intervals  $({\cal I}_w)_{w \in \Sigma}$,  
                 for which   each  restriction $T|_{\cal I_w}:{\cal I}_w\rightarrow\, ]0, 1[ $ is  strictly monotone, {\rm surjective},  of class ${\cal C}^2$.   The inverse branch $h_w:\, ]0, 1[ \rightarrow {\cal I}_w$ of the branch $T|_{\cal I_w}$ is extended into a map  $ \cal I \mapsto \overline{{\cal I}_w}$ also denoted by $h_w$, that is thus  of class $\cal C^2$.
   \end{itemize}
\smallskip

\begin{itemize}  
        \item[$(e)$]  When $\cal I$ is endowed with  a  probability measure $\mu$, with a strictly positive  density $ \phi  \in {\cal C}^1([0, 1])$,  
 this gives rise to  a  measured dynamical system $(\cal I, T, \mu)$.  
\end{itemize}
\end{definition}
Both the  studied systems and their  associated jump systems belong to this class.

\medskip
There are three main hypotheses in the definition: the surjectivity hypothesis asked for each branch $T|_{\cal I_w}$, and two regularity hypotheses, the $\cal C^2$ regularity asked for the branches $T|_{\cal I_w}$ and the $\cal{C}^1$ regularity asked for the density $\phi$.  Whereas  it is  often asked  in this context for the measure $\mu$ to be invariant by $T$, (i.e.
 $\mu(T^{-1}  G) = \mu(G)$ for any measurable set $G$), this is not necessarily the case here.

\subsection{Symbolic dynamics}
   The coding map $\sigma$ is only defined on  the set ${\cal I} \setminus C$ where $C=  \{c_w \mid w \in \Sigma \}$
   gathers the subdivision points of the partition $({\cal I}_w)$.
   Each subset $T^{-n } (C)$ is at most denumerable, and it is the same for their union
 that is of measure $0$ for the probability  $\mu$   with a density $\phi \in {\cal C}^1$.  Then,  the subsets
  \vskip 0.1 cm
 \centerline{
 $ {\cal I}_k^\star =  {\cal I} \setminus \bigcup_{n =  0}^kT^{-n } (C), \quad  {\cal I}^\star=  {\cal I} \setminus \bigcup_{n\ge 0}T^{-n } (C)$ }
 \vskip 0.1 cm  are measurable sets   with  a  $\mu$-measure equal to 1.
 Furthermore,   the  trajectory  ${\cal T}(x) =  (x, T(x), \ldots, T^k(x), \ldots)$ of  $x  \in {\cal I}^\ast$
    under the dynamical system $(\cal I, T)$,  gives rises to the encoded trajectories (truncated or  not)
    $$  M_k (x) = (\sigma(x), \sigma(T(x)), \ldots, \sigma (T^k(x))\, ,\quad   M(x) = (\sigma(x),  \sigma(T(x)), \ldots, \sigma (T^k(x)), \ldots)\, $$ resp.\ defined on     ${\cal I}_k^\star$ and ${\cal I}^\star$.

\smallskip
With a prefix $w= w_1w_2  \ldots w_k \in \Sigma^k$ of length $k$, we associate  the  map $h_{w} = h_{w_1} \circ h_{w_2} \circ  \ldots\circ h_{w_k} $;  with  Item$(d)$ of Definition  \ref{def:ds}, the map $h_w$ is well defined on $\cal I$ and  the (closed)  interval
$ h_w(\cal I)$  is called the fundamental interval  relative  to  $w$. It differs from the interval ${\cal I}_w$ that gathers the  reals $x$ for which $M_k(x) = w$ by a denumerable set of points  $\cup_{n =  0}^kT^{-n } (C)$.
  The measures $\mu (h_w(\cal I))$ and $\mu (\cal I_w)$ are thus equal.  
 As the interval $\cal I$ is endowed with a probability $\mu$ that possesses  a density $\phi>0$ of class ${\cal C}^1$, then
the probability  $p(w) = p_\mu(w)$ that the encoded  trajectory $M_k(x)$ equals  $w$ satisfies
$p(w) =
\mu (h_w(\cal I))$.

\smallskip
\textit{Notation}: for all $x\in[0,1]$ and all positive integer $k$, $\cal{I}_k(x)$ will denote the set of points $y$ for which the coding of the trajectory  of  $y$ begin with the same prefix of length $k$ as $x$.

\subsection{Regularly varying functions}\label{subsec:RV}

\begin{definition} \label{def:SV}
    A  positive function $V$ defined on $(0, + \infty)$ is said to be
\begin{itemize}
 
  \item [--] slowly varying at infinity if, for any $t >0$, $V(tx)/V(x)\to 1$ when $x \to +\infty$,
  \item [--] slowly  varying at a point $x_0$  if  $V$ is written as $ V(x) =  W(1/(x-x_0))$  where  $W$ is slowly varying at infinity,
  \item[--] regularly varying with index $\gamma\in{\mathbb R}$ at  infinity  if it is written as $x^\gamma W(x)$, with  a  function $W$ that is slowly varying at infinity,
  \item[--]  regularly varying of index $\gamma\in{\mathbb R}$ at  $x_0$  if $ V(x) =  W(1/(x-x_0))$  where  $W$ is regularly  varying at infinity with index $\gamma$.
\end{itemize}
The set of regularly varying functions at  $x_0$ (with $x_0$ possibly equal to $ \infty $) with index $\gamma$  is  denoted by $\cal{RV}_{x_0}(\gamma)$
and the set of slowly varying functions at $x_0$  is denoted by $\cal{SV}_{x_0}$.
\end{definition}

Regularly varying  functions  
play a crucial  role  in Abelian-Tauberian Theorems (See Section \ref{singana}). As these Abelian-Tauberian  theorems  are an important tool in our method, this explains their role in the paper\footnote{They are also central in the main results of Infinite Ergodic Theory: see Step (4)  in Introduction}.
We collect here properties enjoyed by slowly varying functions. We refer to \cite{BGT} for the proofs and more detailed studies.

\begin{itemize}
        \item[(P1)]  \cite{dB} If $V\in \cal{SV}_0\cap \cal{C}^1((0,1])$, then there exists $\tilde V\in \cal{SV}_0\cap \cal{C}^1((0,1])$ such that $\frac{x\tilde V'(x)}{\tilde V(x)}\to~0$ and for which $V(x)\underset{x\to 0}{\sim}\tilde V(x)$.
        \item[(P2)] The convergence in Definition~\ref{def:SV} for functions in $\cal{SV}_{\infty}$ is locally uniform: for all $(a,b)$ with $0<a<b<\infty$,
                \[
                        \forall \epsilon>0, \exists A>0, \forall x>A, \forall t\in[a,b], \left|\frac{V(tx)}{V(x)}-1\right|<\epsilon.
        \]
\item[(P3)] A  function $V$ belongs to $\cal {SV}_{\infty}\cap\cal{C}^1([0,\infty))$ if and only if it admits the decomposition  
   $$   V(x) = \zeta (x) \exp \left[ \int_1^{x} \frac {\epsilon (t)}{t} dt\right] ,$$
  $  \hbox {with} \quad \zeta\in\cal{C}^1([0,\infty)), \quad   \epsilon (x) \to 0, \quad \zeta(x) \to C,   \ \  (0 < C < \infty) \quad (x \to \infty) $\, .
\item[(P4)]
  If $V \in \cal {SV}_0$, then, for any $\epsilon >0$, there exists $A_\epsilon $ such that, for $0 < x < A_\epsilon$,
  \vskip 0.1 cm
  \centerline{ $x^{\epsilon} \le V(x) \le x^{-\epsilon}\, .$}
\noindent A series with a general term  of the form $n^{\delta} V(x)$ with $\delta<1$ and $V \in {\cal SV}_\infty $ is divergent.
  
\end{itemize}

\subsection{The dynamical systems on study}
We are interested in binary dynamical systems with a regularly varying indifferent fixed point with index $\gamma\ge 1$. They are more precisely described in the following definition.

\begin{definition}\label{def:IRV} \rm {[{$\cal {IRV}$ systems}]}
A measured dynamical system $(I,T,\mu)$ is called binary dynamical systems with an indifferent fixed point of regularly varying type with index $\gamma \ge 1$ --in short $\cal{IRV}(\gamma)$-- when the three following conditions are fulfilled:
\begin{itemize}
        \item[(C1)] (binary and tent-shaped) it satisfies Definition \ref{def:ds} with $\Sigma=\{0,1\}$; the inverse     branch $h_0=a$ is  increasing  and the inverse branch $h_1 = b$ is decreasing;
\item[(C2)] (weakly contracting) $\forall x\in(0,1]$,
$a'(x)<1$ and $b'(x)>-1$\,;
\item[(C3)] (indifferent fixed point of regularly varying type)  the derivative $a'$ satisfies $a'(0)=1$  and is written  for $x \in [0, 1]$ as
$$  \qquad \qquad
        1-a'(x)=x^\gamma V(x), \qquad \hbox{with} \quad
V \in  \cal{SV}_0,  \quad \gamma \ge 1, \quad
        \underset{x\to 0}{\lim}\displaystyle\frac{x V'(x)}{V(x)}=0. $$
        \noindent
        The inverse branch $a$ is written $ a(x)=x(1-u(x)).$
        
\end{itemize}
\end{definition}

{\bf Example:}  The Farey system $([0, 1], T)$  has two  complete inverse branches $a$ and $b$
   \renewcommand{\arraystretch}{1.3}
\[\left\{\begin{array}{l ll }  a : [0, 1]  \rightarrow [0,1/2]& \quad  a(x)={x}/(1+x)\, , \cr
   b: [0, 1] \rightarrow  [1/2,1]& \quad  b(x)= 1/(1+x)\, .\cr
  \end{array}\right.
  \]  
 Then:
 $$a'(x)= \frac {1} {(1+x)^2}, \quad V(x)  = \frac {2+x}{(1+x)^2}, \quad \gamma = 1, \quad V(x)\sim_{x \to 0} 2\,.
 $$
 
\subsection {Remarks on  $\cal{IRV}$ maps}  \label{rmksIRV} Here, we give various remarks on the previous definition.

\smallskip There are many occurrences of systems that are similar to  $\cal{IRV}$,  for instances in \cite{Tha1,Tha2,TZ06}.  Their assumptions about the maps may slightly differ from ours, and they seem to be more general:
 they are not necessarily binary, they may have several indifferent points, and their branches are not complete, but have a Markovian geometry (See the finite image condition, Eqn (8.2) of \cite{TZ06}).
 
 It is a very well known fact that the systems with complete branches and the systems with Markovian  geometry behave essentially  in the same  dynamical way. However, in  the Markov setting, the notations are more involved, and the proofs less transparent.
 This is why we choose our $\cal{IRV}$ model as previously: they are  very close to the usual models,  with less involved notations and proofs.

\smallskip
As already said,  the conditions  of Definition   \ref{def:IRV} are described on the inverse branches $a, b$,   whereas most of usual  systems are described via  direct branches, as in Thaler  \cite{Tha1}, \cite{Pre} or Holland \cite{Ho} .

\smallskip
   The idea of dealing with a  direct branch $A$  of class ${\cal C}^2$ with an indifferent point at $0$   seems  first  due to Manneville and Pommeau \cite{PM}. Then,  there are  studies of
   Thaler, Prellberg,  Holland that  give a precise definition and deal with  maps $T$  whose  direct branches $A$ are  of class ${\cal C}^2$ and written  as
   \vskip 0.1 cm
   \centerline{ $A(x) = x( 1+ x^\gamma \underline V(x))$ with $\underline V$ slowly varying. }
   \vskip 0.1 cm
  We remark that  all the tools Holland needs  in  the study of ``his''  class  can be  in fact expressed with the inverse branch $a$.
   This is why   we  directly define  the class $\cal{IRV}$ via   properties of its  inverse branch $a$, and more precisely via the derivative $a'$ of the inverse branch $a$.  There are two expressions of
   branch $A$ or its inverse $a$,  
  \vskip 0.1 cm
  \centerline{  $ a' (x) = 1- x^\gamma V(x)  \quad \hbox {[the present approach]},$}
  \vskip 0.1 cm  
\centerline{ $      A (x) = x( 1 +x^\gamma  {\underline V}(x)) \quad \hbox{[Holland's approach]} \, .$}
  \vskip 0.1 cm
 Via the Implicit Function Theorem, there  thus exists a relation   between $V$ and $\underline V$  that is however  not straightforward: this explains that the computations made by Holland are often  less direct than ours, notably when  he deals with convexity.

\medskip
 Here are some consequences of Definition~\ref{def:IRV}.

\ \
\smallskip
\paragraph {{\bf  Condition } (C1)} With the hypothesis on branch $a$,   the point $0$ is a fixed point   for $a$ ($a(0) = 0 $). It is not necessary that the  second branch $b$ be  decreasing, but  this hypothesis  makes the study clearer and this happens for the Farey system.

\smallskip
\paragraph{{\bf  Condition }(C2)}
 By the Mean Value theorem, for any $(x, y)$ with  $0 \le x <y \le 1$, there exist $z$ and $t$ in $(x, y)$ such that ,
   \vskip 0.1 cm
   \centerline{  
   $|a(y) -a(x)|= a'(z)(y-x), \qquad |b(y) -b(x)|=|b'(t)|(y-x)$\, .}
   \vskip 0.1 cm
    \noindent Then, the  reals  $t, z$ are in $ (0, 1)$,     and $0< a'(z) <1,  0<|b'(t)| <1$.          
 This entails that  the inverse branches $a$, $b$ of depth one    satisfy  {\sl strict}  Lipschitz conditions, for all $(x,y)$ such that $0\le x<y\le 1$,
\begin{equation} \label{eq:lip}
   0 <  |a(y) - a(x) | <  y -x, \quad   0<  |b(y) - b(x) | < y -x.  
\end{equation}
With an easy recursion, any inverse branch $h_w$ (of any depth)  is weakly contracting and satisfies the inequality
\begin{equation}\label{eq:weaklycontracting}
|h_w (x) -h_w(y)| \le |x-y|,    \quad 0 \le x \le y \le 1.
\end{equation}

\smallskip
\paragraph{{\bf  Condition} (C3)}  Consider a  first inverse branch that satisfies (C1), (C2) and (C3). First,  one can ensure  that $x^\gamma V(x) \in [0, 1]$, so that Condition (C3) is compatible with Conditions (C1) and (C2).

\begin{enumerate}

\smallskip        \item  With the De Bruijn  Property (P1) of the slowly varying functions,  as $V$ is continuous on $(0, 1]$, we choose $V$   with a ratio  $x V'(x)/V(x)$  that goes to 0 when $x$ tends to 0.
        
        \smallskip
        \item
  The map $a$ is  concave in a neighbourhood $[0, x_0[$ of 0, with $x_0>0$. One has indeed
                \begin{equation} \label{concave}
                        a''(x)=-\gamma x^{\gamma-1}V(x)\left[1+\frac{xV'(x)}{V(x)}\right]\sim -\gamma x^{\gamma-1}V(x) \, . \end{equation}
                        The concavity of $a$ near $0$ will be important  in  the proof of Theorem ~\ref {theo:goodclass}.
        
        \smallskip
        \item The condition $\gamma \ge 1$  is  chosen to ensure that, for any $\mu$,  
the tail of the waiting time $W$ of the symbol $1$    has an infinite mean [see Theorem~\ref{theo:waitingRV}].

\smallskip
                        \item The case $\gamma = 1$ is particular. Since $a''$ is of Class ${\cal C}^0$,  it is the same for $V$, and  as $V$ belongs to $\cal{SV}_0 \cap {\cal C}^0(\cal I) $, it  has a {\it positive} limit $L$  as  $x\to 0$  and  this entails  $a''(0)= -L < 0$.

        \smallskip        
        \item  The function $u$ is also regularly varying with index $\gamma$. Indeed,   with an integration by parts, one has
                \[
                        xu(x)=\int_0^x t^\gamma V(t)\ dt=\frac{x^{\gamma+1}}{\gamma +1}V(x)-\int_0^x\frac{t^{\gamma+1}}{\gamma +1}V'(t)\ dt
                \]
\[\hbox{and} \qquad
        \left|xu(x)-\frac{x^{\gamma+1}}{\gamma +1}V(x)\right|\le \frac{xu(x)}{\gamma +1}\max_{t\in[0,x]}\left|\frac{tV'(t)}{V(t)}\right|.
\]
and this maximum goes to zero due to Item (2). This entails
\[
        u(x)\underset{x\to 0^+}{\sim}\frac{x^\gamma V(x)}{\gamma +1}.
\]
From now on, we will write $u(x)=x^\gamma V_1(x)$,  with $V_1\sim V \in\cal{SV}_0$.

\end{enumerate}

\smallskip
\paragraph{{\bf Use of Conditions} (C1), (C2),  (C3). }

It will be proved in the sequel  the following:
\begin{itemize}
  \item [--] With Conditions  (C1) and (C2), the system $(\cal{I},T,\mu)$ is recurrent (Proposition~\ref{prop:recurrence}). Thus,  its waiting time and   its jump system  are well defined.
  
  \smallskip
  \item[--]   With Conditions (C1),  (C2),  (C3),   the tail  $q(n)$ of the waiting time  is regularly varying  (Theorem~\ref{theo:waitingRV});  its generating function $Q(v)$ is itself regularly varying  and is divergent at $v= 1$ (Proposition  \ref{SeqSV}).
  
  \smallskip
  \item[--]   With Conditions (C1),  (C2),  (C3), the jump system belongs to the {Good Class} (Theorem~\ref{theo:goodclass}).
\end{itemize}

\subsection{Recurrence}\label{subsec:recurrence}

 In the sequel,  we deal with  {\it recurrent} systems, i.e., systems   for which,   for $\mu$-almost every $x\in[0,1]$, the coding of the trajectory of $x$ contains an infinite number of symbols $1$. Notice that if $\mu$ were $T$-invariant, the recurrence would follow from the Poincar\'e Recurrence Theorem.

\smallskip
Consider the decreasing  sequence ${\cal N}_\ell$ of subsets of  ${\cal I}$, and its intersection ${\cal N}$,
\begin{equation}  \label{N}
        {\cal N}_\ell := \{  \ x \in \cal I \mid \sum_{i=0}^{\infty}\mathds{1}_{{\cal I}_1}(T^ix) \ge  \ell \}\, \ \  (\ell \ge 1),    \qquad  {\cal N}:= \bigcap_{\ell \ge 1} {\cal N}_\ell \, .
\end{equation}

\begin{definition}\label{def:recurrence}
        The  dynamical system $(\cal I, T,  \mu)$  is  recurrent if $\mu({\cal N})=1$.
\end{definition}

\begin{proposition}\label{prop:recurrence}
        A measured dynamical system $(I,T,\mu)$  that satisfies conditions (C1) and (C2) of  Definition \ref{def:IRV} is recurrent.
\end{proposition}

\begin{proof}
        \smallskip   The interval $\cal{I}_0$ that gathers all the points $x$ for which the encoded  trajectory begins with a $0$, is equal to $[0,a(1))$ and for all integers $n\geq 1$,  the interval $\cal{I}_{0^n}=[0,a^n(1))$. First, for any $ x\in]0,1]$, the sequence $a^n(x)$ tends to 0: indeed, the sequence $a^n(x)$ is  non zero and strictly decreasing, due to Eqn \eqref{eq:lip}.  It is thus convergent  and, as $a$ is continuous,  its limit is the only fixed point for $a$, namely $0$.

\smallskip          
Then, any interval ${\cal I}_{w\cdot 0^n}$ associated  with a word $w \in \{0, 1\}^\star$ is written as  
\vskip 0.1 cm
\centerline{ ${\cal I}_{w\cdot 0^n} = h_w({\cal I}_{0^n}) =[
h_w(0), h_w(a^n(1))]. $}
\vskip 0.1 cm
Since the density $\phi$ of the measure $\mu$ is in ${\cal C}^1([0,1])$, it is bounded and
\[
  \mu ({\cal I}_{w 0^n} ) = \mu (h_w({\cal I}_{0^n}))=\left|\int_{h_w(0)}^{h_w(a^n(1))} \phi(u) du\right|\le\left(\sup_{[0,1]}\phi\right)|h_w(a^n(1)) -h_w(0)|
\]
 With condition $(C2)$,   and Eqn \eqref{eq:weaklycontracting}, $h_w$ is weakly contracting. Then, Relation  
 $ |h_w(0) -h_w(a^n(1))| \le a^n(1) $ entails  the inequality $p_{\mu}(w 0^n)  \le  \left(\sup_{[0,1]}\phi\right)  \, a^n(1)$, and  
\begin{equation}\label{eq:recurrence}
  \lim_{n\to\infty}p_{\mu}(w 0^n)=0.
\end{equation}

\medskip
We are now in position to prove by induction on $\ell$ that $\mu(\cal{N}_{\ell})=1$.

For $\ell=1$, using disjoint union and \eqref{eq:recurrence}, we get
\[
  \mu(\cal{N}_1)=\sum_{k\geq 0}p_{\mu}(0^k1)=\lim_{n\to\infty}\sum_{k\le n}p_{\mu}(0^k1)=1-\lim_{n\to\infty}p_{\mu}(0^n)=1.
\]
To go from $\ell$ to $\ell+1$, write
\[
  \mu(\cal{N}_{\ell+1})=\sum_{k_1,\dots,k_{\ell}}\sum_{k_{\ell+1}}p_{\mu}(0^{k_1}1\dots 0^{k_{\ell}}10^{k_{\ell+1}}1),
\]
and for $k_1\dots k_{\ell}$ fixed, using disjoint union and \eqref{eq:recurrence}, we get
\begin{align*}
        \sum_{k_{\ell+1}\geq 0}p_{\mu}(0^{k_1}1\dots 0^{k_{\ell}}10^{k_{\ell+1}}1)&=p_{\mu}(0^{k_1}1\dots 0^{k_{\ell}})-\lim_{n\to\infty}p_{\mu}(0^{k_1}1\dots 0^{k_{\ell}}0^n)\\
                                                                                                                                                         &=p_{\mu}(0^{k_1}1\dots 0^{k_{\ell}}).
\end{align*}
Using the induction hypothesis concludes the proof.
\end{proof}

\subsection{Waiting time}
 For a recurrent measured dynamical system $(\cal{I},T,\mu)$, denote by $W_0$ the \textit{hitting  time}, i.e., the time  to hit ${\cal I}_1$; then   
\[
  W(x)= 1+  W_0(x) \qquad W_0(x) =  \min \{k \ge 0 \mid T^k(x) \in {\cal I}_1\}  
\]
 is the time to wait for the beginning of the second block of the form $0^k1$.
It is finite $\mu$-almost everywhere (i.e., on the set $\cal N $).\\ For any integer $n\geq 0$,    the $\mu$-measure  $q_{\mu}(n)$  of the tail $\{W>n\}$ of the distribution of the waiting time satisfies 
\begin{equation}\label{qmu}
        q_{\mu}(n) = \mu(W>n)= \mu({\cal I}_{0^n})=\mu([0,a^n(1)])\,, 
 \end{equation}
 where $a^n$ denotes the $n$-th iterate of map  $a$.   When  $\mu$ is  the Lebesgue measure,  the equality  $q(n)=a^n(1)$ holds. \\
  Using  Definition  \ref{def:ds}(e),
 Proposition~\ref{aux}  in Section~\ref{subsec:weak-Abel},  establishes an asymptotic  relation between 
$q_\mu(n)$ and $q(n)$,  namely, 
 \begin{equation}\label{q-equiv}
        q_{\mu}(n)\underset{n\to\infty}{\sim}\phi(0)q(n).
\end{equation}
The sequence $q_{\mu}(n)$  may be extended into a  piecewise constant function $q_{\mu}:[0,\infty)\to[0,1]$,
  \[
         \forall x\in[n, n+1), \quad q_{\mu}(x)=q_\mu(n) = \mu(W>n),
 \]
 and the sequence $n \mapsto q_{\mu}(n)$ will be said regularly varying if the function $x \mapsto q_{\mu}(x)$ is regularly varying.

\medskip
For a $\cal{IRV}(\gamma)$ dynamical system, we will prove that the regularly varying property of $(1-a')$  is transfered into the same kind of property for the waiting time:

 \begin{theorem}\label{theo:waitingRV}
         Let $(\cal I, T,\mu)$ be a $\cal{IRV}(\gamma)$ dynamical system with  index $\gamma \ge 1$. Then,   for any measure $\mu$ of Definition \ref{def:ds}, 
        \begin{itemize} 
        \item[$(a)$] 
        the tail  $q_{\mu}(n)$ of the waiting time  is regularly varying at infinity with index $-1/\gamma$ and  satisfies
\begin{equation} \label{qmubis}
  q_\mu(n) = n^{-1/\gamma} \tilde V_\mu(n), \quad  \tilde V_\mu(n) \in \cal{SV}_\infty; \quad \text{ for $\gamma = 1$, $\tilde V_\mu$ has a posive limit .}
        \end{equation}
\item [$(b)$]   The generating function $Q_\mu(v)=\sum_{n\geq 1} q_{\mu}(n)v^n$  tends to $\infty$   as $v \to 1^-$.
\end{itemize}
\end{theorem}

\begin{remark}  Item $(a)$ entails Item $(b)$ with Property (P4) of slowy varying functions. We will  focus on Item $(a)$. 
\end{remark}

\subsection{Jump map}
The $\textit{jump map}$ $\widehat T: [0,1]\to[0,1]$  (see \cite{Sch}) is defined from  $T$, with the waiting time $W$,
\[
\widehat T(x):= \left\{
    \begin{array}{ll}
        T^{W(x)}(x) & \mbox{if } x\neq 0\\
    0 & \mbox{if } x= 0
    \end{array}\right.
\]
This map $\widehat T$ jumps over the blocks $0^k1$. It  is defined $\mu$-almost everywhere on the whole interval $[0,1]$ and  is a variant  of induced map. The inducing procedure is very classical in dynamical systems and the induced map $\widehat T$ has better expanding properties than the initial map $T$ (see next section).

 \begin{proposition}\label{prop:jump}  
When a system $(\cal I, T,\mu)$ fulfills conditions (C1) and (C2) in Definition \ref{def:IRV}, the jump system
 $ (\cal I,\widehat  T) $ is   defined a.e  and described  in the context of Definition ~\ref{def:ds} as follows:
  \begin{itemize}

      \item[$(a)$]  Its alphabet is the set of prefixes $\widehat \Sigma= \{0^k 1\mid k \ge 0 \}$,  in bijection with   $ \mathbb N$,

     \item[$(b)$]  the   {topological } partition   is defined by the intervals, (for $m\ge 1$)
    
     \vskip 0.1 cm
     \centerline{$ \cal J_m = \cal I_{0^{m-1} 1}= ]q(m) ,  q(m-1)[ $}
     and  the  set of subdivision points  is $\widehat  C = \{ q(n) \mid n \ge 0 \} \cup \{0\}$,

    \item[$(c)$]  the coding map $\widehat \sigma$ is  constant on each ${\cal J}_m$ and equals $m$,

    \item[$(d)$] the  map $\widehat T$ is  defined on  the union  of  intervals  ${\cal  J}_m$ for $m \ge 1$.  
          The inverse of the   restriction $\widehat T_m : {\cal J}_m \rightarrow ]0, 1[ $ is  
      $g_m:  ]0, 1[ \rightarrow {\cal J}_m$, that   is extended into a map  $ \cal I \rightarrow [q(m), q(m+1)]$  equal to
      $ g_m = a^{m-1} \circ b$.
      \end{itemize}
     \end{proposition}
    
     The intervals $\cal J_m$, for $m\ge 1$ are particular fundamental intervals of the initial system, with the equality $\cal J_m = \cal I_{0^{m-1} 1}$.

\subsection{The Good Class}
  We ask stronger conditions on the jump system, that is asked to belong to  the Good Class. Such a class  has been  introduced   in \cite{BaVa} and  widely used in \cite{CeVa}.
  
\begin{definition} [Good Class] \label{def:goodclass}
        A  system $({\cal I},\widehat T)$, whose  characteristics  are defined  in  Proposition~\ref{prop:jump},  belongs to the \textit{Good Class} if:
        \begin{itemize}
 \item[$(a)$] The convergence abscissa  of its Dirichlet series
 $ \Delta(s) = \sum_{m \ge 1} |{\cal J}_m|^s $
   is stricly less than 1.
  \item [$(b)$] The  system $\widehat T$ is strictly contracting: denoting by $\cal G$ the set of inverse branches $g_m$, there exists a contraction ratio $\eta <1$;
  \vskip 0.1 cm
  \centerline{ $
  \eta = \limsup_{n \to \infty}  \eta_n , \qquad\hbox{ with} \quad  \eta_n = \max \{ |g'(x)|\mid  g \in  {\cal G}^n, x \in  I\} \, .$}
  \vskip 0.1 cm
      \item[$(c)$]   Its inverse branches $g_m = a^{m-1} \circ b$  (of depth one)  satisfy the  {\rm bounded distortion}  property,
      \begin{equation} \label{distora} \exists  L\ge 1, \ \forall m \ge 1, \ \forall (x, y) \in {\cal I}^2, \quad \hbox{one has} \quad   \displaystyle { \frac 1 L \le  \left| \frac {g'_m (x) }{g'_m(y)}\right| \le   L}\, .\end{equation}
      \end{itemize}
\end{definition}

\begin{theorem}
\label{theo:goodclass}
         $(a)$ For any $\cal{IRV}(\gamma)$ dynamical system $(\cal I, T,\mu)$, the jump system ${\cal B}~=~({\cal I},\widehat T)$ belongs to the \textit{Good Class}.
        
         $(b)$  The system $\cal B$ admits an invariant probability measure, absolutely continuous with respect to Lebesgue measure, denoted here by $\nu$ and a positive and finite Kolmogorov entropy ${\cal E}_{\nu}( \cal B)$. 
\end{theorem}

\section{ Properties  of  $\cal{IRV}$ systems: waiting time and jump systems.  }\label{sec:goodclass}

This section is devoted to the proof of Theorem~\ref{theo:waitingRV}  (about waiting time) and Theorem~\ref{theo:goodclass} $(b)$ (about jump systems).

  \subsection{The tail of the waiting time is regularly varying} \label{qnDR}
  Recall that with our notations, the first  inverse branch of the dynamical system writes
  \[
          a(x)=x(1-u(x))\quad\text{and}\quad a'(x)=1-x^{\gamma}V(x).
  \]
 This gives rise to a recurrence  for the sequence $q(n)=a^n(1)$,
  \begin{equation} \label{recqn}
  q(0) = 1, \quad q(n+1)  = q(n) \big (1- u(q(n)) \big )\, .
   \end{equation}

  \smallskip
  The next proposition  is based on a result due to Aaronson \cite{Aa2} and Holland \cite{Ho}, adapted to our case. It  describes  the behaviour of  the sequence $q(n)$  and is a step to prove that  $q(n)$ (and thus $q_\mu(n)$) is regularly varying.

   \begin{proposition}\label{prop:qn}
            The sequence $q(n)$ associated with a  $\cal{IRV}(\gamma)$ dynamical systems $(\cal{I},T,\mu)$, satisfies
           \begin{itemize}
                   \item[$(i)$]           \begin{equation} \label{eq:ratioV1}
  \frac{V(q(n))}{V(q(n+1))} = 1 + o(u(q(n))\, ,
\end{equation}
\item[$(ii)$]
\begin{equation}\label{eq:v}
        u(q(n)) \sim  \frac 1 {\gamma n}\quad   (n \to \infty) \, .
\end{equation}

\end{itemize}
     \end{proposition}

     \begin{proof}
$(i)$ The proof of \eqref{eq:ratioV1} goes as follows.
  When $V$ is of class ${\cal C}^1$, with $V (0) \not = 0$,  one  uses Property $(P3)$ in Section~\ref{subsec:RV} to get
$$
 V(x) = \zeta (x) \exp \left[ \int_x^{1} \frac {\epsilon (t)}{t} dt\right] , \qquad \hbox {with} \quad \zeta  \in {\cal C}^1, \ \ \epsilon \in {\cal C}^0, \qquad \lim_{t\to 0}\epsilon(t)=0. $$
Then, the estimates hold
\begin{equation} \label{ratioV11}  \log  \frac {V(q(n))}{V(q(n+1))}  =  \log \frac {\zeta (q(n))}  {\zeta (q(n+1))}+  o\left( \log  \frac {q(n)} {q(n +1)}\right)\, .
 \end{equation}
 The estimate
 \vskip 0.1 cm
 \centerline{$ \displaystyle \log  \tfrac {q(n)} {q(n+1)}  =-  \log (1- u(q(n) ) \sim  u(q(n)) \, , $ \qquad \quad  }
  \vskip 0.1 cm
 entails that the second term in \eqref{ratioV11}  is $o(u(q(n))$.   Moreover,
\vskip 0.1 cm
  \centerline{ as $\zeta \in {\cal C}^1$, with $\zeta(x) = C + O(|x|),  \ \ \ {C \not = 0}$, }
    the  first  term  in \eqref{ratioV11}  satisfies,
$$ \log \tfrac {\zeta (q(n))}  {\zeta (q(n+1))} =  O( \zeta (q(n+1)) - \zeta (q(n)) = O (q(n+1)- q(n) )  = O(q(n) u(q(n))) \, $$
 and it is of smaller  order than the second term. This entails an  estimate  $o(u(q(n))$ for \eqref{ratioV11} and thus proves Item $(i)$.
 
 \medskip
  $(ii)$ Let's turn to the proof of \eqref{eq:v}. Remind,  with  Item (3)   after Definition \ref{def:IRV},   that there exists $V_1\in\cal{SV}_0$ such that $u(x)=x^{\gamma}V_1(x)$.
  We use \eqref{recqn}  and the two estimates
   $$
   \frac 1 {u(q(n+1))}  =  \frac 1 {q(n+1)^\gamma V_1(q(n+1)) } \quad \text{and}
   \quad   \frac 1 {u(q(n))} = \frac 1 {q(n)^\gamma V_1(q(n))}\, .$$
    This entails
      $$
    \frac 1 {u(q(n+1))}  =
  \frac 1 {u(q(n))} \cdot   \frac 1 { (1- u(q(n)))^\gamma}  \cdot \frac {V_1(q(n))}{V_1(q(n+1))}\, .$$
   Then, the difference satisfies,
  \begin{equation} \label{diff}    \frac 1 {u(q(n+1))}   -   \frac 1 {u(q(n))}  =   \frac 1 {u(q(n))}   \left[   \frac 1 { (1- u(q(n)))^\gamma}  \cdot \frac {V_1(q(n))}{V_1(q(n+1))} -1\right]\, .
  \end{equation}
  \smallskip
  Using  in  \eqref{diff} the estimate  obtained in Item $(i)$ leads to the estimate,
   $$  \frac 1 {u(q(n+1))}   -   \frac 1 {u(q(n))}  =  \frac 1 {u(q(n))}  \left( \left[  1+ \gamma u(q(n)   + o(u(q(n)^2 )\right]  \left[ 1 +o(u(q(n)) \right]  -1\right) $$
 $$ \hbox{and thus} \qquad   \frac 1 {u(q(n+1))}   -   \frac 1 {u(q(n))} = \gamma  + o(1) \, .$$
   Taking the sum of the previous estimates,
    we obtain
   \begin{equation} \label{estv1}
    \frac 1 {u(q(n))}    = \gamma n + o(n)\, ,
    \quad u(q(n)) = \frac 1 {\gamma n}(1+ \epsilon (n)), \quad (n \to \infty) \, .
    \end{equation}
\end{proof}

We are now in position to prove that $q(n)$ is regularly varying (Theorem~\ref{theo:waitingRV}).

\begin{proof}[Proof of Theorem~\ref{theo:waitingRV}] 
        Remind that $u(x)=x^\gamma V_1(x)$ with $V_1\in\cal{SV}_0$.  With
the equivalence relation $u(q(n))\sim\frac{1}{\gamma n}$, this entails
\begin{equation}  \label{q(n)}
         q(n) =\Big(  \frac 1 {\gamma n}\Big)^ {1/\gamma }  \tilde V(n) ^{1/\gamma} \quad  \hbox {with}  \quad \tilde V(n)\sim \frac{1}{V_1\left(q(n)\right)}\, .
\end{equation}
 We now   prove that $\tilde V\in\cal{SV}_{\infty}$. Fix $t>0$, one has
\[
\frac{\tilde V(tn)}{\tilde V(n)}=\frac{V_1(q(n))}{V_1(q(nt))}.
\]
The local uniform convergence of functions in $\cal{SV}_0$ entails
\[
\forall \epsilon>0, \exists \eta>0, \forall x<\eta, \forall t'>0, \left|\frac{V_1(t'x)}{V_1(x)}-1\right|<\epsilon
\]
and since $q(n)\to 0$, there exists $N$ such that for $n>N$, $q(n)<\eta$. Applying the local uniform convergence above with $x=q(n)$ and $t'=q(nt)/q(n)$ gives
\[
\forall \epsilon>0, \exists N>0, \forall n>N, \left|\frac{V_1(q(tn))}{V_1(q(n))}-1\right|<\epsilon.
\]
This implies that $\tilde V$  defined in  Eqn \eqref{q(n)} is slowly varying at infinity and   $q(n)$ is regularly varying at infinity with index $-1/\gamma$ and function $\tilde V$. Remark that, for $\gamma = 1$, the function $V_1$ is continuous at $x \to 0$  with  $V_1(0) = L> 0$. Then, as $q(n) \to 0$ (as $n \to \infty$) the function $\tilde V(n)$ tends to  a finite limit $ 1/L$ as $n \to \infty$.  

\smallskip With Footnote \ref{q}, all the asymptotic  results   we have obtained for  $q(n)$ extend to $q_\mu(n)$.

\end{proof}

\subsection{The jump system belongs to the Good Class} \label{DRGC}
  This Section is devoted to the proof of  Theorem~\ref{theo:goodclass} $(a)$.  There are three properties to be proven. The proof of Theorem ~\ref{theo:goodclass} $(b)$ will be done in Proposition   \ref{GvsProp} (Items $(ii)$ and $(iv)$).

\medskip
{\sl Property $(a)$ of the Good Class: convergence abscissa of the Dirichlet series.}

First, $|\cal{J}_{m+1}|=q(m)-q(m+1)=q(m)u(q(m))$.
It has been proved  in  item $(ii)$ in Proposition~\ref{prop:qn} that,  for $m$ large enough,
\[
u(q(m))\le\frac{K}{m}.
\]
 It has been proved also in Proposition~\ref{theo:waitingRV} that $q(n)\in\cal{RV}_{\infty}(-1/\gamma)$. Then, it follows, using property (P3) of the slowly varying functions (see Section~\ref{subsec:RV}), that for all $\epsilon>0$, for $m$ large enough
\[
        q(m)\le m^{\epsilon-1/\gamma}.
\]
Choosing $\epsilon=1/(2\gamma)$ entails that,  for $m$ large,  enough
\[
        q(m)-q(m+1)\le\frac{K}{n^{1+1/2\gamma}}.
\]
This implies that the abscissa of convergence of the Dirichlet series is less that $(1+1/(2\gamma))^{-1}$ which is strictly less than one.
\medskip

{\sl  Property $(b)$ of the Good Class:  strict contraction.}  There are two cases depending on the position of the derivative $b'(0)$ with respect to 1.We prove the following:
\begin{itemize}
        \item[$(i)$]  For a  system which satisfies (C1) and (C2),  then  
                 \vskip 0.1 cm
         \centerline{ $
       \eta_1 <1 \quad \hbox{when $ |b'(0)| <1$}, \qquad  \eta_1 = 1, \eta_2 <1 \quad \hbox{ when $ |b'(0)|= 1$.}$}
       \vskip 0.1 cm
   \item[$(ii)$] For any  system that satisfies (C1) and (C2),   the inequalities hold  for $n \ge 2$,
        \vskip 0.1 cm
        \centerline{   $  \eta_n \le \underline {\eta}_2 ^{ 1+ {\lfloor { (n-2) /2 }\rfloor} } \quad \hbox{with} \quad  \underline {\eta}_2 = \min (\eta_1^2, \eta_2)  <1$ \, .}
\end{itemize}

        Item $(i)$.  The derivative $g'_m$  of the   branch $g_m = a^{m-1}\circ b$ of the  jump system  $\cal B$ satisfies
  \begin{equation} \label{der}  |g'_m(x)| = |b'(x)|   \ \  (m = 1), \quad  |g'_m(x)| = |b'(x)|  
  \prod_{\ell = 1}^{m-1}  |a'( a^{\ell-1} \circ b(x))| \ \ (m \ge 2) \, .
  \end{equation}
  With the intervals  ${\cal J}_\ell$ defined in  Proposition \ref{prop:jump}$(i)$  for $\ell  \ge 1$,  and   $\cal {J}_0 = \cal I$,   we define
    \vskip 0.1 cm
    \centerline{ $  \alpha_m = \max \{ a'(x) \mid x \in {\cal J}_m\}, \ \ (m \ge 1),  \quad  \beta_m =  \max \{ |b'(x)| \mid x \in {\cal J}_m\}, \ \ (m\ge 0)\, .  $}   \vskip 0.1 cm
     For $m \ge 1$, the inequalities $\alpha_m   <1$ and $\beta_m <1$ lead to the bounds
     \vskip 0.1 cm
     \centerline{$\gamma_m  =  \prod_{ \ell = 1}^{m-1} \alpha_\ell < \alpha_1$, \quad $\sup_{m \ge 1}  \beta_m \le 1$.  }

\medskip
  In the case of  a system  for which $|b'(0)| <1$, the first factor  in \eqref{der}  is at most $\beta_0 <1$  whereas  the second factor is   at most  equal to
  $\gamma_m $ and thus at most $\alpha_1 \le 1$.
 
 \medskip  
  In the case of  a system  for which $b'(0)| = 1$,   we consider  the branches of depth 2, of the form  $g_m\circ g_n$ associated with an integer pair $(m, n)$, let  
  \vskip 0.1 cm
  \centerline{ $A(m, n) := \sup\{ |(g_m\circ g_n)'(x)| \mid x \in [0, 1] \}, \quad m \ge 1, n \ge 1 $}   and  consider four  cases:  
\vskip 0.1 cm  
 \centerline{ $(m = n = 1), \ \ (m\ge 2, \  n= 1),  \ \   (n \ge 2, \ m = 1),  \ \ (m \ge 2,\  n\ge 2)$.}
 \vskip 0.1 cm
 Then, there is a  bound for $A(m, n)$ in each of the four cases, as follows:
 \vskip -0.3cm

$$ \begin{array}{llll}(m = 1,\  n= 1): & \beta_1  & (m \ge 2,\  n = 1):  & \alpha_1    \cr
   (m = 1, \ n \ge 2):  & \beta_n\,  \alpha_1  & (m \ge 2, \ n \ge 2):  &  \alpha_1^2\, .
\cr
\end{array}
$$
 This entails
 \vskip 0.1 cm \centerline{
$ \eta_2  = \sup \{A (m, n) \mid m, n \ge 1\}  \le  \sup (\beta_1,  \alpha_1,  \alpha_1 \sup_{n\ge 2}  \beta_n, \alpha_1^2 ) \le \max (\beta_1, \alpha_1) <1\, .$}

\medskip{} Item $(ii)$. Clear with multiplicativity of derivatives.

\smallskip  
 {\sl Property $(c)$ of the Good Class: distortion. }
  
  \smallskip
   For each branch $a, b$ we denote by $\delta(a), \delta (b)$ the finite bounds,
   \begin{equation} \label{bo}
   \delta(a) = \max_{(x, y)\in {\cal I}^2 }\frac{|a'(x)|}{|a'(y)|}, \qquad \delta(b) = \max_{(x, y)\in {\cal I}^2} \frac{|b'(x)|}{|b'(y)|} \, .
   \end{equation}
   We also remark that the distortion ratio is  expressed as  a derivative
  \begin{equation} \label{distorh}  
  \frac {|h''(x)|}{|h'(x)|} = \frac {d}{dx}\Big(\log |h'(x)|  \Big)\quad \hbox{and thus}   \quad \left| \log \frac { |h'(x)|} {  |h'(y)|} \right| = \left|\int_x^y  \frac {|h''(u)|}{|h'(t)|} dt\right|  \, .\end{equation}
 With \eqref{der},   the  derivative $g'_m$ of the  inverse  branch $g_m = a^{m-1}\circ b$  satisfies,
    \begin{equation} \label{distor} \quad   \log  \frac { |g'_m(x)| }{|g'_m(y)|} =  \log \frac{|b'(x)|} {|b'(y)|} + \sum_{\ell = 0}^{m-2} A_ \ell, \quad A_\ell =  \log \frac  { |a'( a^{\ell} \circ b(x))|  } { |a'( a^{\ell} \circ b(y))|  } \, .
\end{equation}
  Each  term $A_\ell$   involves  two points
  that belong to  
  \vskip 0.1 cm
  \centerline{ ${\cal J}_{\ell+1} =  [a^\ell  \circ b(1)  , a^\ell  \circ b(0)]= [q(\ell+1), q(\ell)]$. }

\medskip
By item (4) of Section \ref{rmksIRV}, there exists $x_0>0$ such that $a$ is concave on $[0,x_0]$. As each interval ${\cal J}_\ell $  satisfies ${\cal J}_{\ell +1}\subset  [0, q(\ell)]$ and since $q(\ell) \to 0$,     there is an integer  $M$  for which, for any $ \ell \ge  M$, one has $q(\ell)   \le x_0$.  Then,  
   we  may apply  \eqref{distorh} to any pair of points of the interval $\cal {J}_\ell$.  Moreover $a'(0) = 1$  and $|a'(x)|$ is unifomly bounded below on $[0, x_0]$.    This   entails the estimate for $\ell  \ge M$,
\begin{equation} \label  {qltheta}|A_\ell|
   \le K \left| \int_{ a^{\ell} \circ b(x)}^{a^{\ell} \circ b(y)}\, |a''(t)|dt\right|.
   \end{equation}
 Now,  as the sequence  $q(n)$   is decreasing, we obtain,
\[
  |A_\ell|\le K \left| \int_{ a^{\ell} \circ b(0)}^{a^{\ell} \circ b(1)}\,| a''(t)| dt\right| = K\left|\int_{q(\ell)}^{q(\ell+1)}|a''(t)|\ dt\right| = K\int_{q(\ell+1)}^{q(\ell)} |a''(t)|\ dt \,
\]
and, taking the sum,  we get
\[
  \sum_{\ell\geq M}|A_\ell| \le  K \int_0^{q(M)} |a''(t) | dt \le KL  x_0\, ,
\]
where $L$ is the bound of $|a''|$ on the interval $[0,x_0]$.

\smallskip
 For $\ell \le M$,  using the bound \eqref{bo},    and  the estimate $q(M) \sim M^{-1/\gamma}$, the sum for indices $\ell  \le  M$ in \eqref{distor} is less  than
    \vskip 0.1 cm
    \centerline{$ M \log \delta (a) + \log \delta(b) \sim x_0^{-\gamma}  \log \delta (a) + \log \delta(b)$.}
\vskip 0.1 cm
        This entails,  for any $(x, y) \in {\cal I}^2 $ and for any  integer $m$,  the final distortion bound,
\[
         \log    \frac {|g'_m(x)|}{|g'_m(y)| } \le   \log\delta(b) +x_0^{-\gamma} \, \log\delta(a)  + KL\  x_0\, .
\]
 This concludes the proof of the distortion and thus the proof of  Theorem~\ref{theo:goodclass}$(a)$.

\section{Statement of the results, outline of the method}\label{sec:outline}

We first present the three random variables $N_k, X_k, S_k$  that will be studied,  then, in Section \ref {Lambdamu}, the   trivariate  generating series $\Lambda_\mu (v, t, s)$ and their  occurrences in the study of the  variables $N_k, X_k, S_k$, via their generating series of moments of  order $\ell$. We state Theorem \ref{theo:gf}  that describes the behaviour of these generating functions as the main parameter $v$ tends to 1.  In Section \ref{singana}, we recall the Abelian-Theorem which  extracts the behaviour of moments of order $\ell$. The limit theorems are deduced from the methods of moments.

\subsection{Three random variables. }

 We  study three  random variables  $N_k, X_k, S_k$ which are actually piecewise constant  functions  on each interval ${\cal I}_k(x)$.
 
 \smallskip With any $x \in [0, 1]$, we associate  its encoding trajectory  $w\in\{0,1\}^k$, and we deal with  the number $n(w)$ of symbols $1$ in $w$ together with  the measure theoretic information  $-\log p_{\mu}(w)$ brought by $w$.

\smallskip
\paragraph{\textbf{Number of ones}} For $x\in[0,1]$, denote by $N_k(x)$ the number of symbols $1$ in the  encoded trajectory $w$ of length $k$  of $x$,
                \[
                        N_k(x)=n(w) \, . \]                
 \paragraph{\textbf{Information function of the initial system}} For $x\in[0,1]$, denote by $X_k(x)$  the information brought by the encoded trajectory $w$ of length $k$ of $x$;
                \[
                        X_k(x)=-\log\mu({\cal I}_w)\, .
                \]
\paragraph{\textbf{Shannon ratio}} For $x\in[0,1]$  whose encoded trajectory $w$ of length $k$ of $x$  satisfies $n(w)  \not = 0$, denote by $S_k(x)$ the ratio
        \[
                S_k(x)=\frac{X_k(x)}{N_k(x)}\, ,
        \]
 which equals the local  information ``per block'' :  $S_k(x) = -\log p_\mu(w)/n(w)$ when $x$ belongs to the interval $\cal I_w$ of depth $k$ with $n(w) \not = 0$.
 
 \medskip
There is also an interesting auxilliary parameter :
 
 \smallskip
 \paragraph{\textbf{Information function of the jump  system}} For $x \in [0, 1]$, denote by $Y_k(x)$ the information brought by the encoded trajectory  of lengh $k$\ of the jump system \footnote{Remark that there is no relation between this last index $k$ and  the index $k$ that appears in the first three parameters.}.

\subsection {Moments of order $\ell$.}  \label {moments}As these  three variables are staircase functions,   their moments of order $\ell$  satisfy for any $\ell \ge 1$
\[
        \E_\mu[N_k^\ell ] =  \sum_{w \in \{0, 1\}^ k}  p_\mu(w) \, n^\ell(w), \qquad
        \E_\mu[X_k^\ell ] =  (-1)^{\ell}\sum_{w \in \{0, 1\}^ k}  p_\mu(w)(\log p_\mu(w))^\ell\, ,
\]
 \[
         \E_\mu[S_k^\ell ] =  (-1)^{\ell}\sum_{w \in \{0, 1\}^ k\setminus \{0\}^k}  p_\mu(w) \,  \left(\frac {\log p_\mu(w)}{n(w)}\right)^\ell.
\]

Consider  a probability measure  $\mu$ which is absolutely continuous with respect to Lebesgue measure.

\smallskip
For the initial system, the expectation $\E_\mu[X_k]$  is related to the measure-theoretical entropy of the system $(I,T,\mu)$. When the density of $\mu$ is of class ${\cal C}^1$, we will see in  Theorem \ref{theo:moments}  that  this entropy  $\cal E_{\mu}(\cal S)$ is well defined and equal to zero.

\smallskip
 For the jump system, the expectations $\E_\mu[Y_k]$  are  related to the measure-theoretical entropy of the jump system:  we will see in Proposition \ref{GvsProp} that there exists a measure $\nu$ invariant  by the jump system, and the measure-theoretical entropy of the jump system with respect to $\nu$ is well defined and strictly positive.

\medskip
In the study of the three variables $N_k,X_k, S_k$,  our main tool will be the generating functions of their  moments of order $\ell$ that are denoted  by
\begin{equation} \label {Nell}
 N_\mu ^{\langle \ell\rangle} (v) = \sum_{k \ge 1}  \E_\mu[N_k^\ell] \, v^k , \quad X_\mu^{\langle \ell\rangle} (v) = \sum_{k \ge 1}  \E_\mu[X_k^\ell]\,  v^k, \quad S_\mu^{\langle \ell \rangle} (v) = \sum_{k \ge 1}  \E_\mu[S_k^\ell]\,  v^k \, .
   \end{equation}

\subsection{The trivariate generating function $\Lambda_\mu$} \label{Lambdamu}

It  proves convenient  to  first deal with the following  trivariate generating function ($v\in(0,1], s\in\mathbb C, t\in\mathbb C$)
 \begin{equation} \label{Lambda} \Lambda_\mu  (v,t,s)=\sum_{w\in  \{0, 1\}^\star }v^{|w|}\, e^{t n(w)}\, p_\mu(w)^s\, ,
\end{equation}
 where    the variable $v$ marks the length $|w|$ of the word $w$ (its number of symbols), and  the variable $e^t $ marks the number of ones in $w$. There is also a variant
 \begin{equation} \label{Lambdahat} \widehat \Lambda_\mu  (v,t,s)=\sum_{w\in  \{0, 1\}^\star\setminus \{0\}^k }v^{|w|}\, e^{t\, n(w)}\, p_\mu(w)^s\, ,
\end{equation}
that will be useful in the study of the variable $S_k$.
 We remark  the  easy (and useful) equality,
 \begin{equation} \label{tjrs}
 \Lambda_\mu  (v,0, 1) = \sum_{n \ge 0} v^n \sum_{w\in  \{0, 1\}^n }p_\mu(w) =  \sum_{n \ge 0} v^n = \frac 1 {1-v}.
 \end{equation}

\medskip
The two generating functions  $N_\mu^{\langle \ell \rangle}$, $ X_\mu^{\langle \ell\rangle}$ are (formal)  derivatives  of the function $\Lambda_\mu$. More precisely,
 for any function $L(v, t, s)$, we denote by $\partial_t$ and $\partial_s$  
the derivations
$$ \partial_ t L(v, t, s)=  \frac {\partial } {\partial  t}  L(v, t, s) , \qquad \partial_s L(v, t, s) =  \frac {\partial } {\partial  s}   L(v, t, s)\,  , $$
and the following equalities hold
 \renewcommand{\arraystretch}{1.5}
 \begin{equation} \label{MN}  \left\{ \begin{array} {lllll}
N_\mu^{\langle \ell\rangle} (v) &=\partial_t^\ell \  [\Lambda_\mu(v,t,s)]{\Big |}_{t = 0, s = 1}\, ,\cr
X_\mu^{\langle \ell \rangle} (v)&=(-1) ^\ell\partial_s^\ell\ [\Lambda_\mu (v,t,s)]{\Big |}_{t= 0, s= 1}\, \cr
\end{array} \right. .
\end{equation}
The generating function  $ S_\mu^{\langle \ell\rangle}$  is related to the function $\widehat \Lambda_\mu$  via  a mixture of derivatives wrt the variable $s$ and integrations  wrt $t$.
 With
 the operator
\[
I_{t} : F \mapsto \int_{-\infty} ^{t}  F(v, u, s) du\, ,
\]
  the relation holds,   for any $\ell \ge 1$,
\begin{equation}\label {Skell}
        S_\mu^{\langle \ell\rangle}  (v) =  I_{t}^{\ell} \circ \partial_{s}^{\ell} \, [\widehat \Lambda_\mu](v, t, s)  ]{\Big |}_{t= 0, s= 1} \, .
 \end{equation}

\subsection{The main result on generating functions. }

  Theorem \ref{TriA}  provides  alternative expressions for  $ \Lambda_\mu$ and $\widehat \Lambda_\mu$,  in terms of the operators $e^t {\mathbb G}_{v, s} (I- e^t {\mathbb G}_{v, s})^{-1}$. We are thus  led to  study  the quasi-inverse $$e^t {\mathbb G}_{v, s} (I- e^t {\mathbb G}_{v, s})^{-1}\, , $$ and,  with Relations \eqref{MN} and \eqref{Skell},   its derivatives $\partial_t, \partial_s$ together  with  the integral operator $I_t$.

\smallskip   
 Recall that $\nu$ denotes the invariant probability measure of the jump system $\cal B$ and ${\cal E}_{\nu}({\cal B})$ its (positive and finite) Kolmogorov entropy (which will be proven to exist). We consider the generating function $Q_\nu(v)$ of the  probabilities $q_\nu(n)$, and  
we obtain the following:

\begin{theorem}\label{theo:gf} {\rm [Generating functions $N_\mu^{\langle \ell\rangle}  (v)$,   $X_\mu^{\langle \ell\rangle}  (v)$ and  $S_\mu^{\langle \ell\rangle}  (v)$]} Let $(\cal I, T, \mu)$ be a $\cal{IRV}(\gamma)$ dynamical system.
 Consider  its jump system,  with its  invariant  probability measure  $\nu$  and its entropy  ${\cal E}_\nu(\cal B)$.
The following three relations hold:
\begin{align*}
  (1-v) N_\mu^{\langle \ell\rangle}(v)&\underset{v \to 1^-}{\sim} \ell !  \left[ \frac {1} { (1-v)  Q_\nu( v)}\right]^\ell,\\
  (1-v) X_\mu^{\langle \ell \rangle}(v)&\underset{v \to 1^-}{\sim}\ell ! \left[ \frac {  \cal E_\nu({\cal B})}  { (1-v)  Q_\nu( v)} \right]^\ell,\\
  (1-v) S_\mu^{\langle \ell\rangle}(v)&\underset{v \to 1^-}{\sim}\left({\cal E}_\nu(\cal B) \right)^\ell        .
 \end{align*}
\end{theorem}

\subsection{Abelian and Tauberian Theorems} \label{singana}

  The   general singularity  analysis process   relates the asymptotics of a sequence   and the behaviour of its generating function near the dominant singularity. Generally speaking,
 complex analysis is very often needed. However, in the present context, due to strong positivity properties, it is enough to deal with real analysis, as  we now explain.
 
\medskip
We   perform  a ``round trip'' between the behaviour    (as $n \to \infty$) of the  positive sequence $q_\mu(n)$
and the behaviour (as $v$ real tends to $1^-$) of  the  generating functions $(1-v)N_\mu^{\langle \ell\rangle}(v), (1-v),  X_\mu^{\langle \ell\rangle}(v)$ and $(1-v) S_\mu ^{\langle \ell\rangle} (v)$ when $v\to 1^-$,  
that we now describe more precisely.

\smallskip
We begin with a  (positive) sequence $q_\mu(k)$
and  the partial sum $Q^{(\mu)}_k= q_\mu(0)+ q_\mu(1) + \cdots + q_\mu(k-1)$.   There are three steps:
\begin{itemize}
\smallskip
\item [$(A)$] [Abelian step]
 {An  Abelian Theorem }
 describes  the behaviour of the  generating  function $Q_\mu(v)$   when $v\to 1^-$ along the positive real line from the  asymptotic behaviour of the sequences  $q_\mu(k)$ and $Q^{(\mu)}_k$.
 \smallskip
\item[$(B)$]  Using  Theorem  \ref{theo:gf}   provides  the behaviour of the   generating   functions $(1-v)N_\mu^{\langle \ell\rangle}(v), (1-v),  X_\mu^{\langle \ell\rangle}(v)$, and $(1-v) S_\mu ^{\langle \ell\rangle} (v)$ when $v\to 1^-$ along the positive real line.
\smallskip
\item[$(C)$] [Tauberian step] We return to the asymptotic estimate  of   the partial sums of  coefficients  of the functions  $(1-v)N_\mu^{\langle \ell\rangle}(v), (1-v) X_\mu^{\langle \ell\rangle} (v), (1-v) S_\mu^{\langle \ell\rangle}$ --that resp. coincide with  $ \E_\mu[N_k^\ell]$,  $\E_\mu[X_k^\ell]$, $\E_\mu[S_k^\ell]$ -- via  {a Tauberian Theorem}.
 \end{itemize}

 \medskip
   The following central theorem  (Theorem  \ref{HLKboth}) provides the Abelian step $(A)$ via its implication [$(2) \Longrightarrow (1)$] and the Tauberian  step $(C)$ via its implication [$(1) \Longrightarrow (2)$].

\begin{theorem}[Abelian-Tauberian Theorem. See \cite{P}, \cite{HL}, \cite{K}, revisited in \cite{Fe} section XIII.5 p. 447.] \label{HLKboth}
 
 Consider a real $\rho\ge 0$,  a
 sequence  $r(n) \ge 0$ and its partial sums $R_k =  r(0) +r(1)+ \ldots +r(k-1)$ together with  a function $U$ slowly varying at infinity.    Assume that  the generating function $R(v)=\sum r(n)v^n$ is convergent for $ v \in [0, 1[$.
 
 \smallskip The  two assertions (1) and (2), are equivalent  $$  (1) \quad  R(v)
 \sim_{1^-}   \frac 1 {(1-v)^{\rho}}\,  U\left( \frac 1 {1-v}\right) , \quad
   (2) \quad  R_k\sim_{\infty} \frac 1{ \Gamma(\rho +1)} k^\rho\,  U(k) \ .
  $$
\end{theorem}

We remark that the previous theorem operates a transfer between functions of $\cal{RV}_1$ with index $-\rho$  and sequences of $\cal {RV}_\infty$ of index $\rho$.
\medskip

We now consider the Abelian step and  study  how hypotheses on  the sequence $q_\mu (n)$ may be transfered on the following  generating functions,   for any measure $\mu $ of Definition \ref{def:ds}$(e)$ with density $\phi $  (as $v \to 1^-$),  
\begin{equation} \label{deriv}Q_\mu(v) = \sum_{n \ge 0} q_\mu (n) v^n,\quad  Q_\mu^{[m]}(v)=    \sum_{n \ge 1}  v^n  q_\mu(n)\, (\log q_\mu(n))^m \, .  
\end{equation}
We  will describe  in the following two sections two versions of the Abelian Step.

\subsection{Abelian step [weak version]}\label{subsec:weak-Abel}
  We   first consider in this section  weak hypotheses on the sequence $q_\mu(n)$, i.e.,   a positive sequence $q_\mu(n)$ that tends to $0$,  and for which the series diverges.
 
 \begin{proposition}  \label{aux}  Consider a  positive sequence $q_\mu (n)$ that tends to 0, for which the series diverges.   Then, for any measure $\mu $ of Definition \ref{def:ds}$(e)$ with density $\phi$,   the following holds:
 \begin{itemize}
 \item [$(i)$]
 The generating series   $Q_\mu^{[m]}(v)$  of Eqn \eqref{deriv}  satisfies, 
 for $m\ge 0$,
 $$ Q_\mu^{[m]}(v) = o\left(\frac 1 {1-v}\right),  \quad (v \to 1^- ). $$
  
\item[$(ii)$]
  Let $\Phi \in {\cal C}^1 ({\cal I}^2)$ with diagonal  function $\phi(x) = \Phi(x, x) $. Then,  
  $$ \sum_{n} v^n q(n) \Phi(0, q(n))\underset{v \to 1^-}{\sim}\phi(0) \, Q (v) , \qquad  Q_\mu(v) \underset{v \to 1^-}{\sim}\phi(0) \, Q(v)\, .  $$
  \end{itemize}
  \end{proposition}

 The proof  is based on  the following lemma:
   \begin{lemma}\label{div}  Consider two sequences $a(n),b(n)>0$ and the associated  generating functions  $A(v)$ and $B(v)$.
 Assume  that   the sequences  $a(n)$ and $b(n)$ satisfy
 \vskip 0.1 cm
 \centerline{
 $a(n) = o(b(n)), \quad \sum_{n=0}^\infty b(n)=\infty$; }
 \vskip 0.1 cm
 then  their  associated gf's satisfy $A(v)=o(B(v))$ as $v\to 1^-$.
 \end{lemma}
 
 \begin{proof}
 Fix  $\varepsilon>0$. Since $a(n) = o(b(n))$, there is $K=K_\varepsilon > 0$ such that, for $n\geq K$,  the inequality $a(n)\leq \varepsilon b(n)$ holds. Thus
 the generating function $A(v)$  satisfies
 \[
  0\leq A(v) = \sum_{k=1}^{K-1} a(n) v^n + \sum_{k\geq K} a(n) v^n \leq \sum_{k=1}^{K-1} a(n) v^n + \varepsilon \sum_{k\geq K} b(n) v^n\,.
 \]
 As  $B(v)$ is divergent as $v\to 1^-$,  we remark that  the second sum is $\sim B(v)$ as $v \to 1^-$ Hence, dividing through by $B(v)$, the divergence of $B(v)$ as $v\to 1^-$ implies
 \[
  0\leq \limsup_{v\to 1^-} A(v)/B(v) \leq \varepsilon\,.
 \]
 Being $\varepsilon>0$ arbitrary, we have proved that $A(v)/B(v)\to 0$.
  \end{proof}
 
 \begin{proof} [Proof of Proposition \ref{aux}]
 We use Lemma \ref{div}  with $b(n) = 1$,  and   a sequence $q(n)$  that tends to 0. Then
  the sequence $q_\mu(n)( \log (q_\mu (n)))^m$ also tends to  0.
  
  \smallskip
  As   the set  $[W>n]$ coincides with the interval $[0, q(n)]$,  one has
 \vskip 0.1 cm
 \centerline
 {$q_\mu (n) = \mu\big[W>n\big] = \int_{[W>n]} \phi(x) dx = \int_0^{q(n)} \phi(x) dx \, .$}
 \vskip 0.2 cm
  As $\phi$ is of class ${\cal C}^1$, one has $\phi (x) = \phi (0) + O (x)$  as $x \to 0$. As  $q(n)$ tends to $0$,  we obtain
  \vskip 0.1 cm
  \centerline{$q_\mu(n)=\int_0^{q(n)} \phi(x) dx =  \phi(0)\,  q(n) + O(q(n)^2) $.}
  \vskip 0.1 cm
  We apply  Lemma \ref{div}   to $b(n) = q(n)$ and  $ a(n) = q(n)^2 = o(q(n))$.
  
  \smallskip  
   In the same vein,  
    \vskip 0.1 cm
  \centerline{$\Phi (0, q(n)) = \Phi(0, 0) + O(q(n))\, .$ }
  \vskip 0.1 cm
  We apply  Lemma \ref{div}   to $b(n) = 1$ and  $ a(n) = q(n) = o(1)$.
   \end{proof}

\subsection {Abelian step [strong version]}
When we deal with regularly varying sequences, in particular with the sequences $q_\mu(n)$ that are the tails of the waiting time of a $\cal{IRV}$ system,  we obtain, with the Abelian step of Theorem \ref{HLKboth},  more precise estimates  described in the following theorem:

 \begin {theorem}
  \label{theo:waitingRV-Q}
         Let $(\cal I, T,\mu)$ be a $\cal{IRV}(\gamma)$ dynamical system.  We let $\beta = 1/\gamma$. Then, the generating function  $Q_\mu (v)$ of the tails  $q_\mu(k)$ of the waiting time, together with its derivatives   defined in \eqref{deriv},     satisfies, for any $m \ge 0$,
$$
(1-v)   Q_\mu^{[m]} (v) = (1-v) ^{\beta}  U_{m,\mu}\left( \frac 1 {1-v}\right) \, , $$
with  $U_{m,\mu}  \in \cal{SV}_{\infty}$  and $U_{m}(x)  \sim  \log^{m+1} (x) $ for $\beta = 1$.
\end{theorem}

The Abelian step needs  a precise evaluation of the partial sums
$$ Q_{k, \mu} =  q_\mu(0) +q_\mu(1)+ \cdots +q_\mu(k-1) $$
that is provided in the next proposition:

\begin{proposition} \label{SeqSV}  For a system that belongs to $\cal {IRV}(\gamma)$, the partial sums   of the sequence $q_\mu (k)$ of the tails of the waiting time satisfy  
\[
  Q_{k, \mu} =  k^{1-\beta}  U_{\mu}(k), \quad U_{\mu}\in \cal {SV}_{\infty} \quad \hbox{ with} \quad   U(k) \sim \frac {\log k}{V_1(0)} \quad \hbox{ for $\beta = 1$}\, ,
\]
where the constant $V_1(0)>0$ has been defined at the end of the proof of Theorem~\ref{theo:waitingRV}.
\end{proposition}

 \begin{proof}   [Proof of Proposition \ref{SeqSV}] Using again  Footnote \eqref{q}, we limit ourselves to the case of the Lebesgue measure.

 The estimate of Proposition \ref{SeqSV}  holds when the partial sum is replaced by the integral:  in the book \cite{Fe},  Theorem 1, p. 281,  the precise following result  is  indeed proven.
 
 {\sl When   a sequence $q(k)$  that satisfies Eqn \eqref{qmubis}, writes $k^{-\beta}\tilde V(k)$ with $\beta \in [0, 1]$ and $\tilde V\in\cal{SV}_{\infty}$, then the  following holds for the sequence of integrals $\widehat Q_k$:  
 \begin{equation} \label{Qmu}
 \widehat Q_k= \int_1^k q(x) \, dx \quad \hbox{satisfies} \quad  
         k^{1-  \beta} \,   \widehat   Q_k  \in \cal {SV}_{\infty},  \quad \hbox{and} \quad \widehat Q_k \sim A \log k\quad \hbox{for  $\beta = 1$.}
 \end{equation}
 }
It is then sufficient to prove   the estimate $  Q_k\sim \widehat Q_k$.   The series of general term $q(k)$ is divergent. With  the decomposition
 \[
 \int_1^k q(x)dx=\sum_{\ell =1}^{k-1}\int_\ell^{\ell+1}\ q(x)dx \,
 \]
 and
 the  change of variable  $x = \lambda \ell $ in the integral over $[\ell, \ell+1]$,
 it is sufficient to prove  that  
 \begin{equation} \label{sim}
 \int_\ell ^{\ell+1} q(x) dx  = \ell \int_1^{1+\frac{1}{\ell}}  q(\lambda \ell)d\lambda\, \sim q(\ell)  \quad (\ell \to \infty)\, .
 \end{equation}
   The ratio  between the two terms of Eqn \eqref{sim}  equals
 \begin{equation} \label{sim1}
  \ell \int_1^{1+\frac {1}{\ell}}\frac{q(\lambda \ell)}{q(\ell)}d\lambda.
 \end{equation}
As $q\in\cal{RV}_{\infty}(-\beta)$ with $\beta\le 1$, with Property $(P2)$ of Section~\ref{subsec:RV}, the ratio $q(\lambda \ell)/{q(\ell)}$ tends to $\lambda^{-\beta}$  as $\ell\to\infty$ uniformly in $\lambda\in[1,2]$ and this implies
 \[
         \forall\epsilon>0, \ \exists N_{\epsilon},\  \forall \ell>N_{\epsilon}, \ \forall\lambda\in[1,2],   \quad {\lambda^{-\beta}-\epsilon}<\frac{q(\lambda \ell)}{q(\ell)}<\lambda^{-\beta}+\epsilon.
 \]
By integrating with respect to $\lambda \in [1, 1 +(1/\ell)]$,  it follows  that the ratio of Eqn \eqref{sim1} satisfies  for $\epsilon>0 $ and $\ell>N_{\epsilon},$

when $\beta<1$,
 \begin{equation} \label{betainf1}\frac{\ell}{1-\beta}\left[\left(1+\frac{1}{\ell}\right)^{1-\beta}-1\right]-\epsilon<\ell \int_1^{1+\frac{1}{\ell}}\frac{q(\lambda \ell)}{q(\ell)}d\lambda<\frac{\ell}{1-\beta}\left[\left(1+\frac{1}{\ell}\right)^{1-\beta}-1\right] +\epsilon.
 \end{equation}
 When  $\beta = 1$,  Eqn \eqref{betainf1} is replaced by
  $$ \ell\log \left(1+ \frac{1}{\ell}\right)-\epsilon<\ell \int_1^{1+\frac{1}{\ell}}\frac{q(\lambda \ell)}{q(\ell)}d\lambda< \ell\log \left(1+ \frac{1}{\ell}\right)+\epsilon.$$
  
  In both cases ($\beta<1$ or $\beta = 1$), when  $\ell$ goes to infinity, the left bound in the inequality above tends to $1-\epsilon$ and the right bound to $1+\epsilon$. Making $\epsilon$ go to zero concludes the proof. Moreover, the proof of Theorem~\ref{theo:waitingRV} entails $A=1/V_1(0)$.

\end{proof}

\begin{proof} [Proof of Theorem  \ref{theo:waitingRV-Q}] With Footnote \eqref{q}, we continue with the case when $\mu$ is the Lebesgue measure.

  If the sequence $q(n)$  satisfies Eqn \eqref{qmu},  then, for $\beta\le 1$,   the coefficient  $ q(n) (\log q(n))^m$ of the  function  $Q^{[m]}(v)$ satisfies
 $$ q(n) (\log q(n))^m= n^{-\beta} \tilde V(n)  (\log (n^{-\beta}\tilde V(n)))^m = n^{-\beta}  \tilde V(n) [-\beta \log n + \log \tilde V(n)]^m
 $$
 and thus $ q(n) (\log q(n))^m $ is written $ n^{-\beta} U_m(n)$ with $U_m$ slowly varying.
 When $\beta = 1$,  the term $\tilde V(n)$ is asymptotic to $A$,   the term $\log \tilde V(n)$ tends to a constant, and $ q(n) (\log q(n))^m $is written as $K_m n^{-1} ( \log n )^{m+1}$, for some constant $K_m$.
 The Abelian step in Theorem~\ref{HLKboth} then proves the  estimates   that are stated in  Theorem~\ref{theo:waitingRV-Q}.  
  \end{proof}

\subsection{Tauberian step}  We now describes the Tauberian step which provides asymptotic estimates for the moments of order $\ell$  of  variables $N_k, X_k, S_k$.
 
\begin{theorem}\label{theo:moments} {\rm [Asymptotic behaviour of the moments of order $\ell$  of  variables $N_k, X_k, S_k$] } 
For a system  of $\cal{IRV}(\gamma)$,  set $\beta=1/\gamma$.  
Then 

\smallskip
\begin{itemize} 
\item[$(a)$] The mean values of  variables $ N_k$ and $X_k$ satisfy, with  the sequence  $U_{1,\mu}$ defined in Theorem~\ref{theo:waitingRV-Q}, 
   $$ 
    \E_{\mu}[N_k]\underset{k \to \infty}{\sim}\frac {1}  {\Gamma(\beta+1 )}  \frac {k^{\beta}} {U_{1,\mu}(k)}, \qquad    
    \E_\mu[X_k]\underset{k \to \infty}{\sim}\frac {{\cal E}_\nu(\cal B)}  {\Gamma(\beta+1 )}  \frac {k^{\beta}} {U_{1,\mu}(k)}\, .$$
    The measure-theoretical entropy   of the initial system is equal to zero and the mean number of ones grows sublinearly.
    
    \smallskip 
    \item[$(b)$] For $\ell \ge 1$, the following estimates hold
$$
     \E_\mu[S_k ^\ell] \underset{k \to \infty}{\sim} \left({\cal E}_\nu(\cal B))\right)^\ell $$
   $$         \E_\mu[N_k ^\ell] \underset{k \to \infty}{\sim} \ell !  \,  \frac { \Gamma(\beta +1)^\ell} {\Gamma(\beta \ell +1)} \,  \left( \E_\mu [N_k]\right)^\ell, 
   \qquad 
       \E_\mu [X_k^\ell] \underset{k \to \infty}{\sim} \,\ell !  \frac { \Gamma(\beta +1)^\ell} {\Gamma(\beta \ell +1)}  \, \left( \E_\mu [X_k]\right)^\ell.$$
\end{itemize}

          \end{theorem}

        \begin{proof} [Proof of Theorem~\ref{theo:moments}]  \ \ 

{\bf  Item $(b)$.} We know from Theorem~\ref{theo:waitingRV-Q} that the function $Q_\nu (v)$
  satisfies (1)  of   the Abelian-Tauberian Theorem~\ref{HLKboth}
  with  exponent  $ 1- \beta     \ge 0
  $ and the slowly varying  function  $U_{1,\nu}$.      
  The function
$  (1-v)^\ell Q_\nu^\ell (v)$  satisfies (1) of  the Abelian-Tauberian Theorem
with the exponent  $  (1-\beta)\ell- \ell = -\beta \ell$ and the function $ U_{1,\nu}^\ell$.  
 
 \medskip
{\sl  Case of  the variable $S_k$.} The gf $  (1-v) S_\mu^{\langle \ell \rangle}(v) $
  has positive coefficients, whose partial sums
 of order $k$  coincide  with $\E_\mu[S_k^\ell]$.
This entails, together   with the Tauberian step of Theorem \ref{HLKboth}  and Theorem \ref{theo:gf},  that the sequence
$\E_\mu[S_k^\ell]$ satisfies (2) of the Abelian-Tauberian Theorem with exponent $0$ and sequence  ${\cal E}_\nu(\cal B)^\ell$.
This entails the estimate  
$$    \E_\mu[S_k^\ell] \sim
\left({\cal E}_\nu(\cal B))\right)^\ell \, .$$

\medskip
{\sl  Case of variables $N_k, X_k$.}
   Each of the gfs  $ (1-v) N_\mu^{\langle \ell \rangle}(v),  (1-v) X_\mu^{\langle \ell \rangle}(v)$ has positive coefficients, whose partial sums
 of order $k$  coincide  resp. with $\E_\mu[N_k^\ell], \ \E_\mu[X_k^\ell]$.
 This entails, together   with the Tauberian step of Theorem \ref{HLKboth}  and Theorem \ref{theo:gf},  that the sequences $\E_\mu[N_k^\ell], \E_\mu[X_k^\ell]$ satisfy (2) of the Abelian-Tauberian Theorem  with exponent $\beta \ell$ and sequence $\ell ! /U_{1,\mu}^\ell$.  This entails the estimates,  
\begin{equation} \label{estN1}  \E_\mu[N_k^\ell] \sim
  \frac {k^{\beta\ell} }  {\Gamma(\beta\ell +1 )}  \frac {\ell !} { U_{1,\mu}^\ell}, \qquad  \E_\mu[N_k] \sim
\frac {k^\beta }  {\Gamma(\beta+1 )}  \frac {1} { U_{1,\mu}},    \end{equation} and in the same vein,
  \begin{equation} \label{estN2}  \E_\mu[X_k^\ell] \sim
    \frac {k^{\beta\ell} }  {\Gamma(\beta\ell +1 )}  \frac {\ell } { U_{1,\mu}^\ell}\,  {\cal E}_\nu(\cal B)^\ell , \qquad  \E_\mu[X_k] \sim
    \frac {k^\beta }  {\Gamma(\beta+1 )}  \frac {1} {U_{1,\mu}} \, {\cal E}_\nu(\cal B)\, .
 \end{equation}
Then, there is a relation between the estimates $\E_\mu[N_k^\ell] $ and $\E_\mu [N_k] ^\ell$,  and also a relation between the estimates $\E_\mu[X_k^\ell] $ and $\E_\mu [X_k] ^\ell, $
\begin{equation} \label{power}
 \E_\mu[N_k^\ell] \sim   \ell ! a(\ell)
 \, (\E_\mu[N_k])^\ell , \qquad  \E_\mu[X_k^\ell] \sim \ell !  a(\ell)
 (\E_\mu[X_k])^\ell  \, . \end{equation}
with
$$ a(\ell) = \frac {\Gamma(1+ \beta)^\ell} {\Gamma (1+ \beta \ell)}, \qquad \beta= 1/\gamma \, .$$

\medskip
{\bf Item $(a)$.}   We use the relation described in Section \ref{moments} between the entropy and the expectation $\E_\mu[X_k]$ together with Property (P4) of Section  \ref{subsec:RV}.

\end{proof}

\subsection{Convergences in law: the  method of moments}

\begin{definition} Consider a real  $0 \le \beta \le 1$. A random variable $X$ follows the distribution ${\cal M}(\beta)$ --called the normalized Mittag-Leffler distribution of order $\beta$-- if its  moment generating function satisfies
     \begin{equation} \label{MiLe}
   \E[ \exp (z X ) ] = \sum_{\ell \ge 0} \frac { \Gamma(\beta +1)^\ell} {\Gamma(\beta \ell +1)} \, z^\ell \, .
   \end{equation}
   \end{definition}

   Using the method of moments that can be applied here because the Mittag-Leffler distribution is uniquely determined by its moments, the final  theorem follows in a straightforward way from Theorem~\ref{theo:moments}.

\begin{theorem}\label{theo:distribution}
  Consider  a $\cal{IRV}(\gamma)$ dynamical system $\cal S = (\cal I, T, \mu)$.
    Then:
\begin{itemize}
  \item [--]the normalized random variables $N_k/\E(N_k)$ and $X_k/\E(X_k)$ converge in distribution towards a random variable whose distribution is a normalized Mittag-Leffler distribution ${\cal M}(1/\gamma)$ of order $1/\gamma$.
        \item[--] the random variable $S_k$ converges in distribution, and thus in probability, towards the constant ${\cal E}_{\nu}({\cal B})$.
\end{itemize}
\end{theorem}

\section{Dynamical analysis}\label{sec:dynana}

 We first    
       present the main  principles of dynamical analysis,    where  {\it secant}  transfer operators   generate probabilities.
        Then, Section \ref{dyn-gen}  
provides  in   Theorem  \ref{TriA}   an  alternative expression of the  trivariate generating function $\Lambda_\mu (v, t, s)$ in terms of the transfer operators of the jump system $\mathbb G_{v, t, s}$, together with the secant  function $S[\phi]$ associated   with the density $\phi$ of the measure $\mu$. In Section \ref{firstgoodclass}, we state the main result for the operator $\mathbb G_{1, 0, 1}$, previously obtained in works of Cesaratto and Vall\'ee \cite{CeVa}; then, we use a first perturbation around $(t, s) = (0, 1)$   and obtain  Proposition \ref {GvsProp} that describes the operator $\mathbb G_{1,  t, s}$ associated with a general pair $(t, s)$ close to $(0, 1)$. After this,  we consider the
   weighted transfer operator and deal with a general parameter $v $ (no longer equal to 1). After using perturbation around $v = 1$, we obtain a second result about operator $\mathbb G_{v, 0, 1}$ in Proposition \ref{prop:perturbation}. Finally, we describe in Proposition  \ref{vts}
  properties of  the operator $\mathbb G_{v, t, s}$ for a general triple $(v, t, s)$ close to $(1, 0, 1)$.
  
\subsection{Generating operators and their quasi-inverse $(I-{\mathbb L}_{s, t})^{-1}$.} \label{trans}
     With a complex number $s \in {\mathbb C}$,  we associate  with   a map $g$  of class ${\cal C}^1(\cal I)$,  
 the
 secant  transfer  operator  ${\mathbb M}_{s} \langle g\rangle$    
  $$ {\mathbb M}_{s} \langle g\rangle [F](x, y) :=  \displaystyle {\left|\frac{g(x)-g(y)}{x-y}\right|^s}\, F(g(x), g(y)) \,, $$
which  transforms  a  function
$F$  defined on ${\cal I}^2$  into another function $ {\mathbb M}_s\langle g\rangle [F]$  defined on ${\cal I}^2$.
We   focus on  a  dynamical system $\cal S = (\cal I, T)$ of Definition \ref{def:ds},   consider the case when $g = h_w$ is an inverse branch  (of any depth)    associated with a word $w$. As the branches of the system are surjective, the  equality holds for two inverse branches of the same depth,
$$    {\mathbb M}_{s} \langle g_w\rangle \circ  {\mathbb M}_{s} \langle h_w\rangle  =   {\mathbb M}_{s} \langle g_w \circ  h_w\rangle  \, , $$ and,   the   notation,  that  insists on words,
\vskip 0.1 cm \centerline{  ${\mathbb H}_{s} \langle w\rangle :=  {\mathbb M}_{s} \langle h_w \rangle,$}
 gives rise to a fundamental morphism
  \begin{equation} \label{mor}
 {\mathbb H}_{s} \langle u \cdot w\rangle =  {\mathbb H}_{s} \langle w \rangle \circ {\mathbb H}_{s} \langle u \rangle\, .
 \end{equation}
    
        We  now focus on  binary dynamical systems that satisfies conditions $(C1)$ and $(C2)$ of Definition \ref{def:IRV}.  With  the  shorthand notations,
 \vskip 0.1 cm
  \centerline{
  $ {\mathbb A}_s = {\mathbb H}_s\langle 0 \rangle,  \qquad  {\mathbb B}_s =  {\mathbb H}_s\langle 1 \rangle\, ,  $}
  \vskip 0.1 cm
   the secant  transfer operators of the  system are defined as  the sums,  
 \begin{equation} \label{L}
 {\mathbb L}_s=  {\mathbb A}_s  +  {\mathbb B}_s,    
 \qquad   {\mathbb L}_{t, s}=  {\mathbb A}_s  + e^t{\mathbb B}_s \, ,
 \end{equation}
 where,  in the second expression,  the formal variable $e^t$ marks the symbol one.
 
 \medskip
There is first a formal  direct decomposition  of the quasi-inverse,
  $$   (I- v{\mathbb L}_{t, s})^{-1}   =  (I- v( {\mathbb A}_{s} +  e^t {\mathbb B}_s) )^{-1} =  ( I- v{\mathbb A}_s)^{-1} \circ (I- e^t \, ( v {\mathbb B}_s \circ (I-v {\mathbb A}_s)^{-1} )^{-1} \, , $$
      that  introduces the  (weighted) operators of the jump system
\begin{equation} \label{formalgvs}
        {\mathbb G}_{v, t, s}  = e^t   {\mathbb G}_{v,0,  s}, \qquad \hbox{with} \quad   {\mathbb G}_{v,0,  s} = v \, {\mathbb B}_s \circ (1-v {\mathbb A}_s)^{-1}, \qquad
      \end{equation}
      and leads to the writing
      \begin{equation} \label{formaldec}
         (I- v{\mathbb L}_{t, s})^{-1}  =  ( I- v{\mathbb A}_s)^{-1}  (I- \mathbb G_{v, t, s})^{-1} \, . \end{equation}
 There is   another writing of the previous quasi-inverse, using the  length $|w|$ of $w$,  and the number $n(w)$ of ones.  As each of these quantities is additive\footnote{For two words $w$ and $w'$, one has $|w \cdot w'| = |w| +|w'|$, and $n(w\cdot w') = n(w) +n(w')$},   and due to the morphism  
  \eqref{mor},
the quasi-inverse  also writes as  
\begin{equation} \label{dec-q-inv}    (I- v{\mathbb L}_{t, s})^{-1}   =  \sum_{w\in \{0, 1\}^\star}  v^{|w|}\, e^{tn(w)}\,   {\mathbb H}_s\langle w \rangle \, .
\end{equation}

\subsection{Alternative expression for $\Lambda_\mu$ and $\widehat \Lambda_\mu$} \label{dyn-gen}
  We have  already obtained   alternative expressions  for the quasi-inverse $(I-v{\mathbb L}_{t, s})^{-1}$ in  Eqn \eqref{formaldec} and \eqref{dec-q-inv}.
  We  now  return to the function $\Lambda_\mu(v, t, s)$ itself, with the expression \eqref{Lambda}, and  wish to obtain an alternative expression of $\Lambda_\mu$.  
  When $\mu$ is a measure of density $\phi$,   this is the role of  the function $S[\phi]$:
 
  \begin{definition} { \rm [The function $S[\phi]$]} \label{defSphi}   With a function $\phi$ strictly positive   that belongs to ${\cal C}^1([0, 1])$,
 one associates  the function $S[\phi]$  defined on $ [0, 1]^2$ by  
    \begin{equation} \label{S}
   S[\phi]  (x, y) =   \frac 1 {y-x} \int_x^y \phi(t) dt  
     \, \ \ (x\not = y), \quad S[\phi](x, x) = \phi (x)\,  \ \  .
   \end{equation}
   \end{definition}

\medskip
We now explain  how  this function $S[\phi]$  intervenes in  the expression of  the trivariate function $\Lambda_\mu$ and  how it is related  with the information function.

     \begin{lemma}  \label{pws} {\rm [Generating operators and information function.]} \label{ent-mu}
     Consider  a  measured dynamical system $(\cal I, T, \mu)$ that satisfies Definition \ref{def:ds}. The following holds:
    
      \begin{itemize}
\item [$(a)$] The  secant operator   ${\mathbb H}_{s} \langle w\rangle $ is a generating operator for  probabilities of  the  fundamental intervals $\cal{I}_w$ of the system $(\cal I, T, \mu)$,
   \begin{equation}\label{genmu}   \mu({\cal I}_w)^s = {\mathbb H}_{s} \langle w \rangle  [S[\phi]^s] (0, 1) \, .
   \end{equation}
  \item[$(b)$]  There is an alternative expression for the function $\Lambda_\mu$, in terms of the operator $\mathbb L_{s, t}$ defined in \eqref{L},
$$ \Lambda_\mu(v, t, s) = (I- v{\mathbb L}_{t, s})^{-1} [ S[\phi]^s] (0, 1)\, .$$
\item[$(c)$]  The information function $Y_k$  of the jump system is expressed with the transfer operator ${\mathbb G}_{1,0, s}$
\vskip 0.1 cm
\centerline{  $  \E_\mu[Y_k] = -  \frac {d}{ds}  \bigg( {\mathbb G}_{1, 0, s}^k [[S[\phi]^s]  \bigg) {\Big |}_{s = 1}  (0, 1)$\, ; }

\vskip 0.1 cm
\item[$(d)$]  When   $\phi$  is strictly positive and belongs to  ${\cal C}^1([0, 1])$,     the function  $S[\phi]$  belongs to ${\cal C}^1([0, 1]^2)$ with a norm\footnote{The norm $\|\cdot\|_0 $ is the norm sup and the norm  $\|F\|$ on ${\cal C}^1([0,  1]^2)$ is  $$ \|F\| = \|F\|_ 0 + \left\|\frac{\partial F}{\partial x}{}\right\|_0+ \left\|\frac{\partial F}{\partial y}{}\right\|_0$$.}
  $$ \|S^s[\phi] \|_0  \le  r_\phi^s, \qquad   \|D(S[\phi]^s)\|_0  \le s \,  r_\phi^{s-1} \,  \|\phi'\|_0 , $$
  that involves  the constant   $r_\phi = \max (\|\phi\|_0,  \| 1/ \phi\|_0)$.

 \end{itemize}
 \end{lemma}

 \begin{proof}
 Item   $(a)$ With the definition of  the function $S[\phi]$ and  operators ${\mathbb H}_{s} \langle w \rangle $, one has, for  $(x, y) = (0, 1)$
 $$   \mu({\cal I}_w)^s=  \left|  \int_{h_w(0)}^{h_w(1)} \phi (u) du\right|^s =    \left| h_w(0) -h_w(1) \right|^s
 \left| \frac 1 {h_w(0)-h_w(1)}\right|^s \,\left| \int_{h_w(0)}^{h_w(1)} \phi (u) du\right|^s \, , $$
 and the equalities hold
 \begin{equation} \label{compo}
 \mu(\cal I_w)^s = {\mathbb H}_s \langle w\rangle [S^s[\phi] ](0, 1), \qquad  \mu(\cal I_{w\cdot w'})^s=  {\mathbb H}_s \langle w\rangle \circ  {\mathbb H}_s \langle w'\rangle  [S^s[\phi] ](0, 1) \, .
\end{equation}

 \smallskip
Item $(b)$  Clear  with  \eqref{dec-q-inv}.

\smallskip
Item $(c)$   We recall  the expression ${\cal J}_m = {\cal I}_{(0^{m-1} 1)}$ related to the definition of the jump system.  The  expectation  $\E_\mu [Y_k]$  of the information function of the jump system
 is the derivative (wrt to $s$) of the expression
\begin{equation}   \label {infofn}\sum_{m \in \mathbb N^k} \mu(\cal J_m)^s, \qquad  \cal J_{m_1  \ldots m_k}  =  {\cal I}_{(0^{m_1-1} 1)\cdot (0^{m_2-1} 1)\ldots (0^{m_k-1} 1)}
\end{equation}
 Begin with the case $k = 1$. With  the fundamental morphism,   one has
 $$ \mu(\cal J_m)^s = \mu ( {\cal I}_{(0^{m-1} 1)})^s =
  {\mathbb H}_{s} \langle 0^{m-1} 1 \rangle  [S[\phi]^s] (0, 1)  =
 { \mathbb B}_s \circ {\mathbb A}_s^{m-1}  [S[\phi]^s] (0, 1)\, ,  $$
 and thus
 $$ \sum_{m \ge 1}   \mu(\cal J_m)^s = {\mathbb G}_{1, 0, s}   [S[\phi]^s] (0, 1) \, .$$
 Now, with  properties of the transfer operator $\mathbb G_{v, t, s}$,  and Eqn \eqref {compo}, the property   holds for a general $k$,
 $$ \sum_{m \in {\mathbb N}^k}  \mu(\cal J_m)^s = {\mathbb G}_{1, 0, s} ^k [S[\phi]^s] (0, 1)\, .$$
Taking the derivative with respect to $s$ leads to Item (c).

 \smallskip
Item $(d)$  The function  $F$
 defined by $F(x) = \int_0^x \phi(t) dt$  belongs to ${\cal C}^2 ([0, 1])$ and satisfies $F'(x) = \phi(x)$. For $x \not = y$, one has
 $$
D (S[\phi]^s) (x, y)  = s \, S[\phi]^{s-1}D (S[\phi]) (x, y),$$
and Taylor-Lagrange formula implies
$$\frac {\partial }{ \partial x} S[\phi] (x, y)  =  \frac 1{(y-x)^2} \left( F(y) -F(x) - (y-x) F'(x)\right) =    \tfrac 1 2 F''(\theta) =   \tfrac 1 2 \phi'(\theta)$$
for  some  $ \theta \in ]x, y[ $ and the same for $\frac{\partial}{\partial y}$. This entails, for any pair $(x, y)$ with $x \not = y$,
\[
\left|\frac {\partial }{ \partial x} S[\phi] (x, y)\right|+\left|\frac {\partial }{ \partial y} S[\phi] (x, y)\right| \le
 \|\phi'\|_0.
\]
  At the point $(x, x)$ of the diagonal, one has,  with the Mean Value Theorem, with possibly $x = 0$ and any $z$,
$$
  S[\phi] (z, x) - S[\phi] (x, x)  =
   \frac 1 {(z-x)} \left(  F(z) -F(x) -   (z-x)  F'(x) \right)= \tfrac 1 2  (z-x) F''(\theta)$$
   with some $\theta \in ]z, x[$. This entails  the continuity of $S[\phi]$ at  point $(x, x)$ together with the bound, for any $(x,  x)$,  
\[
   \left|\frac {\partial }{ \partial x} S[\phi] (x, x)\right|+\left|\frac {\partial }{ \partial y} S[\phi] (x, x)\right| \le  
\|\phi'\|_0.
\]
   \end{proof}

 Using Item $(b)$ of Lemma \ref{pws},
the iterate ${\mathbb A}_s^n$ satisfies, for  a function $L$ defined on $\cal {I}^2$ and $(x, y)\in {\cal I}^2$,
 $$ {\mathbb A}_s^n[L] (x, y) = \left|  \frac {a^n(x)-a^n(y)}{x-y} \right|^s L(a^n(x),a^n(y)) \, .$$
 The branch $a^k$ satisfies  $a^{k}(0)= 0$ and $a^k(1) = q(k)$ (with $q(k)$  is the tail of the waiting time), and
 ${\mathbb A}_s^n[L] (0, 1)$ together with $ (I- v{\mathbb A}_s)^{-1} [L] (0, 1)$ are  expressed with  the sequence $q(n)$,  as
 $$ {\mathbb A}^n_s[L](0, 1)  = \ q(n)^s\, L( 0,  q(n)),  \qquad (I- v{\mathbb A}_s)^{-1} [L] (0, 1)  = \sum_{n \ge 0} v^n\,  q(n)^s\,   L(0, q(n))\, .$$
 This will lead to the final expressions of Theorem \ref{TriA}:
  
 \begin{theorem}  \label{TriA}  {\rm [Alternative expressions  for a   measured dynamical system   $(I, T, \mu) $  that satisfies Conditions $(C1)$ and $(C2)$  of Definition \ref{def:IRV}.]}
 Consider  a  dynamical  system   $(\cal I, T) $   that satisfies Conditions $(C1)$ and $(C2)$  of Definition \ref{def:IRV} and its weighted secant transfer operator $\mathbb G_{v, t, s}$ defined in \eqref{formalgvs}.
The  trivariate generating functions  $\Lambda_\mu$   and $\widehat \Lambda_\mu$  defined in \eqref{Lambda} involve the quasi-inverse $(I-\mathbb G_{v, t, s})^{-1}$  applied to the function $S^s[\phi]$ defined in \eqref{S},
and, with   the sequence $q(n)= a^n(1)$,  the equalities hold
\begin{equation*}
\left\{
\begin{array}{rcl}
  \Lambda_\mu(v, t, s)  &=&    \sum_{n \ge 0}  v^n \, q(n)^s \,  (I-{\mathbb G}_{v,t,  s})^{-1} [S^s[\phi]] \,  (0, q(n)) \, , \\
  \widehat \Lambda_\mu(v, t, s) &=&
   \sum_{n \ge 0}  v^n \, q(n)^s \,  {\mathbb G}_{v, t, s} \, (I-{\mathbb G}_{v,t,  s})^{-1} [S^s[\phi]] \,  (0, q(n)) \, .
\end{array}\right.
 \end{equation*}
  \end{theorem}

 The expressions obtained in Theorem \ref{TriA}  will be  the starting points of our further analyses.
 
 \medskip Due to its central role in  Theorem \ref{TriA}, the main  operator of interest is    
the   quasi-inverse of the (weighted) operator ${\mathbb G}_{v,t,  s}$ of the jump system. It is   defined in  \eqref{formalgvs}   for a real $v \le 1$  and complex numbers  $t, s$ with  $\Im s > s_0$  (where $s_0$ is the  convergence abscissa of the  Dirichlet series $\Delta(s)$).  
In  terms of the inverse  branches $g_m = a^{m-1} \circ b$ of the jump system, the operator  ${\mathbb G}_{v, t, s}$
writes as
 \begin{equation} \label{mGs}  {\mathbb  G}_{v, t, s}=
  \sum_{m \ge 1} v^m \,  {\mathbb G}^{[m]}_{1, t, s} \, ,
  \end{equation}
  \begin{equation} \label{mGs1}  \hbox{with} \quad
  {\mathbb G}^{[m]}_{1, t, s} [F](x, y) = e^t \left| \frac { g_m(x)- g_m(y)}{x-y}\right|^s F(g_m(x), g_m(y))\, .
 \end{equation}  


 \subsection{Some elements  of functional analysis}  \label{propfunc}
Before beginning the analysis,    we first  recall   some basic facts of functional analysis. Then, as Perturbation Theory  plays a central role, we describe the two notions of perturbation theory which occurs in the paper. Finally, we describe  some basic facts on analytic operarors.  
  
  \medskip
  $\bf (A)$ {\it Functional spaces.} The space  $\cal A$  of  bounded operators $\mathbb H:  {\cal C}^1({\cal I}^2)\rightarrow {\cal C}^1({\cal I}^2)$
 is endowed with the   norm $\|\cdot\|$  that is subordinate to the norm
 $\|\cdot\|$ defined on   ${\cal C}^1({\cal I}^2)$ by
\begin{equation} \label{normC1}\|F\| =  \|F\|_0 + \left\|\frac{\partial F}{\partial x}\right\|_0+ \left\|\frac{\partial F}{\partial y}\right\|_0, \qquad  \|G\|_0=  \sup_{(x, y) \in {\cal I}^2 } \|G(x, y)\|\, .
\end{equation}  
This  is  a Banach space endowed with the norm  
$ \| \mathbb H \|  = \sup_{\|F\| \le 1}  \| \mathbb H [F] \| $.

\medskip
$\bf (B)$ {\it Property $\cal D(\lambda, \mathbb P, \mathbb R, \rho)$. }
In our context, any   operator  of interest $ \mathbb H $
 admits   a simple dominant eigenvalue $\lambda$ with  $|\lambda|\le 1$, and the remainder of  its spectrum  $\sigma(\mathbb H )\setminus \{\lambda\}$
is separated  from $\lambda$  
by a spectral gap: any other element of its spectrum  has a modulus $\rho$  with $\rho < | \lambda|\le 1$.
 Then
 $ \mathbb H$ decomposes  in $\cal A$ as
$  \mathbb H = \lambda \mathbb P + \mathbb Q$
where $\mathbb P$ is the dominant projector and $\mathbb Q$ is the  projector associated with  the remainder of the spectrum, with a spectral radius $\rho < \lambda$.
The  quasi-inverse $ (I- \mathbb H)^{-1}$ satisfies  
 \begin{equation} \label{R} (I- \mathbb H)^{-1} = \frac 1 {1-\lambda} \mathbb P +  \mathbb R, \qquad\hbox{with} \quad    \mathbb R = (I- {\mathbb Q})^{-1}\, .
 \end{equation}
 Due to the spectral gap,  the quasi-inverse $\mathbb R$  defined in \eqref{R}
 belongs to $\cal A$.  Then  decomposition \eqref{R} holds in $\cal A$ except when $\lambda = 1$, where the first factor exhibits a singular part.  We  will use deeply  in Section 6 operators with such a property $\cal D (\lambda, \mathbb P, \mathbb Q, \rho)$,  together with their decomposition \eqref{R}.
 
 \medskip
$\bf (C)$   {\it Abel's Continuity Theorem on $\cal A$.} [see Ahlfors, \cite{Ahl}]
 Consider  a series $\mathbb H(v) = \sum_{m \ge 1} v^m {\mathbb H}_m$ which involves  a  sequence ${\mathbb H}_m \in {\cal A}$
and assume that  the series  ${\mathbb H}(v)$ is convergent in $\cal A$ for $v$ real in $[0, 1]$. Then
$\lim_{v \to 1^-} {\mathbb  H}(v) = {\mathbb H}(1)\, .$
  
   \medskip    
  $\bf (D)$ {\it Analytic operator. }
  Consider a  bi-disk ${\cal D} = \cal T \times \cal S $ of $\mathbb C^2$ and a point $(t_0, s_0)$ of  $\cal D$.  
  Assume that for $(t, s) \in \cal D$ the operator ${\mathbb H}_{t, s}$ belongs to $\cal A$.\\
  The operator  ${\mathbb H}_{ t, s}$ is analytic  at $(t_0, s_0)$  if  there exist
  two operators belonging to $\cal A$ and denoted by
  $$\left(\partial_s \,  {\mathbb H}_{t, s}\right)_{(t_0,  s_0)}, \quad \left(\partial_t \, {\mathbb H}_{t, s}\right)_{(t_0,  s_0)}$$
      \begin{equation*} \hbox{  for which \qquad  }
\left\{
\begin{array}{c}
 \lim_{h \to 0} \, \tfrac 1 h\,   \left\Vert  {\mathbb H}_{t_0+h, s_0} -  {\mathbb H}_{t_0, s_0}- h\, \left(\partial_t \,  {\mathbb H}_{t, s}\right)_{(t_0,  s_0)} \right\Vert = 0\, , \\
  \lim_{h \to 0} \,  \tfrac 1 h\,   \left\Vert  {\mathbb H}_{t_0,s_0+h} -  {\mathbb H}_{t_0, s_0}- h \, \left(\partial_s \,  {\mathbb H}_{t, s}\right)_{(t_0,  s_0)}  \right\Vert= 0\,.
\end{array}\right.
 \end{equation*}

\medskip
$\bf (E)$ {\it Computations \`a la Cauchy for operators.}  The book of Lorch \cite{Lo} [pages 91-98]  well explains how  classical tools (integration of functions along a curve,   Cauchy's formula) are  generalized to the present case of operators.

\smallskip
Consider an operator  ${\mathbb H}_{ t, s} \in \cal A$,  analytic on  the bi-disk $\cal D$ of center $(0, 1)$. Then, for  a  closed curve $ \gamma$  enclosed in
$\cal D$,  for which $(0, 1) \not \in \gamma$,  one has:
 $$ {\mathbb H}_{0, 1} =  \left( \frac 1 {2i\pi} \right)^2 \int_{\gamma} \frac 1 { t (s-1)}  \mathbb H_{t,s} \, dt ds \, , $$
$$ \Big[ \partial_t^k \, \partial_s^\ell \, {\mathbb H }_{t, s}\Big]_{0, 1}
 = \left( \frac 1 {2i\pi} \right)^2 \,\left[\frac 1{(k+1)! (\ell+1)!}  \right]\int_{\gamma}  \frac { \mathbb H_{t,s}}{t ^k (s-1)^\ell} \, dt \, ds \, .$$

\medskip
$\bf (F)$ {\it   Resolvent  map, resolvent set. }
We associate with  an operator $\mathbb H$, its  resolvent  map $\mathbb S_\mathbb H$  and its resolvent set $\gamma(\mathbb H)$,
$$ {\mathbb S}_{\mathbb H} :  u \to  (u \, I -\mathbb H)^{-1}, \qquad \gamma(\mathbb H):=\{ u \in \mathbb C \mid (u I - \mathbb H)^{-1}  \  \  \hbox{exists}\}. $$
 The map $(\mathbb H, u)  \mapsto  {\mathbb S}_{\mathbb H}(u) $ is continuous.

\begin{figure}
\begin{tabular} {ll}
\begin{minipage} {5cm}
\begin{tikzpicture}[scale=2.5]

\draw[thin] (-1.15,0)--(1.15,0);
\draw[thin] (0,-1.15)--(0,1.15);



\fill[color=gray] (-0.02,0) circle (0.4);
\draw[thick]                 (-0.02,0) circle (0.4);

\node at (0,0)
{{\tiny $\sigma({\mathbb G}_{1,0,1})\setminus\{\lambda\}$}};


\draw[thick]
(-0.60,0.30)
.. controls (-0.72,0.05) and (-0.68,-0.30)
    .. (-0.45,-0.55)
.. controls (-0.15,-0.68) and (0.22,-0.63)
    .. (0.38,-0.42)
.. controls (0.52,-0.18) and (0.48,0.18)
    .. (0.33,0.42)
.. controls (0.12,0.56) and (-0.35,0.50)
    .. (-0.60,0.30);

\node at (0.4,-0.55) {$C'$};


\draw[thick]
(0.78,0.22)
.. controls (0.87,0.18) and (0.88,-0.05)
    .. (0.84,-0.28)
.. controls (0.80,-0.45) and (0.67,-0.44)
    .. (0.63,-0.22)
.. controls (0.60,-0.02) and (0.64,0.18)
    .. (0.78,0.22);

\node at (0.73,-0.50) {$C$};


\draw[thick] (0.74,0.02)--(0.74,-0.02);
\node[below] at (0.74,-0.02) {$\{\lambda\}$};

\node at (1.08,-0.12) {$1$};

\end{tikzpicture}
\end{minipage} 

\qquad 
\begin{minipage}{5cm}

\begin{tikzpicture}[scale=2.5]

\draw[thin] (-1.15,0)--(1.15,0);
\draw[thin] (0,-1.15)--(0,1.15);



\fill[color=gray] (-0.02,0) circle (0.47);
\draw[thick]                 (-0.02,0) circle (0.47);

\node at (0,0)
{$\Sigma\setminus \Lambda$};


\draw[dashed]  (-0.02,0) circle (0.4);


\draw[thick]
(-0.75,0.48)
.. controls (-1.12,0.05) and (-0.68,-0.65)
    .. (-0.55,-0.65)
.. controls (-0.15,-0.68) and (0.22,-0.63)
    .. (0.38,-0.42)
.. controls (0.62,-0.18) and (0.58,0.18)
    .. (0.33,0.52)
.. controls (0.12,0.66) and (-0.35,0.70)
    .. (-0.75,0.48);

\node at (0.45,-0.55) {${\widehat C'}$};


\draw[thick]
(0.8,0.32)
.. controls (0.87,0.38) and (0.98,-0.05)
    .. (0.94,-0.28)
.. controls (0.80,-0.45) and (0.67,-0.44)
    .. (0.6,-0.22)
.. controls (0.55,-0.02) and (0.64,0.18)
    .. (0.8,0.32);

\node at (0.73,-0.50) {$\widehat C$};


\draw[thick] (0.74,0.02)--(0.74,-0.02);
\node[below] at (0.74,-0.02) {$\Lambda$};

\node at (1.08,-0.12) {$1$};


\draw[dashed]
(-0.60,0.30)
.. controls (-0.72,0.05) and (-0.68,-0.30)
    .. (-0.45,-0.55)
.. controls (-0.15,-0.68) and (0.22,-0.63)
    .. (0.38,-0.42)
.. controls (0.52,-0.18) and (0.48,0.18)
    .. (0.33,0.42)
.. controls (0.12,0.56) and (-0.35,0.50)
    .. (-0.60,0.30);



\draw[dashed]
(0.78,0.22)
.. controls (0.87,0.18) and (0.88,-0.05)
    .. (0.84,-0.28)
.. controls (0.80,-0.45) and (0.67,-0.44)
    .. (0.63,-0.22)
.. controls (0.60,-0.02) and (0.64,0.18)
    .. (0.78,0.22);


\end{tikzpicture}
\end{minipage}
\end{tabular} 
\caption{ \label{spectrum}
On the left, representation of the spectrum $ \sigma (\mathbb G_{1,0,1})$ -- 
On the right, representation of the set  $\Sigma$ that contains  the union of  the spectra $\sigma (\mathbb G_{v, t, s})$  when $(v, t, s) $ belongs to the neighborhood $ \cal W$ of $(1, 0, 1)$ and illustration of the proof of Prop \ref{vts} Item $(iii)$.
}
\end{figure}
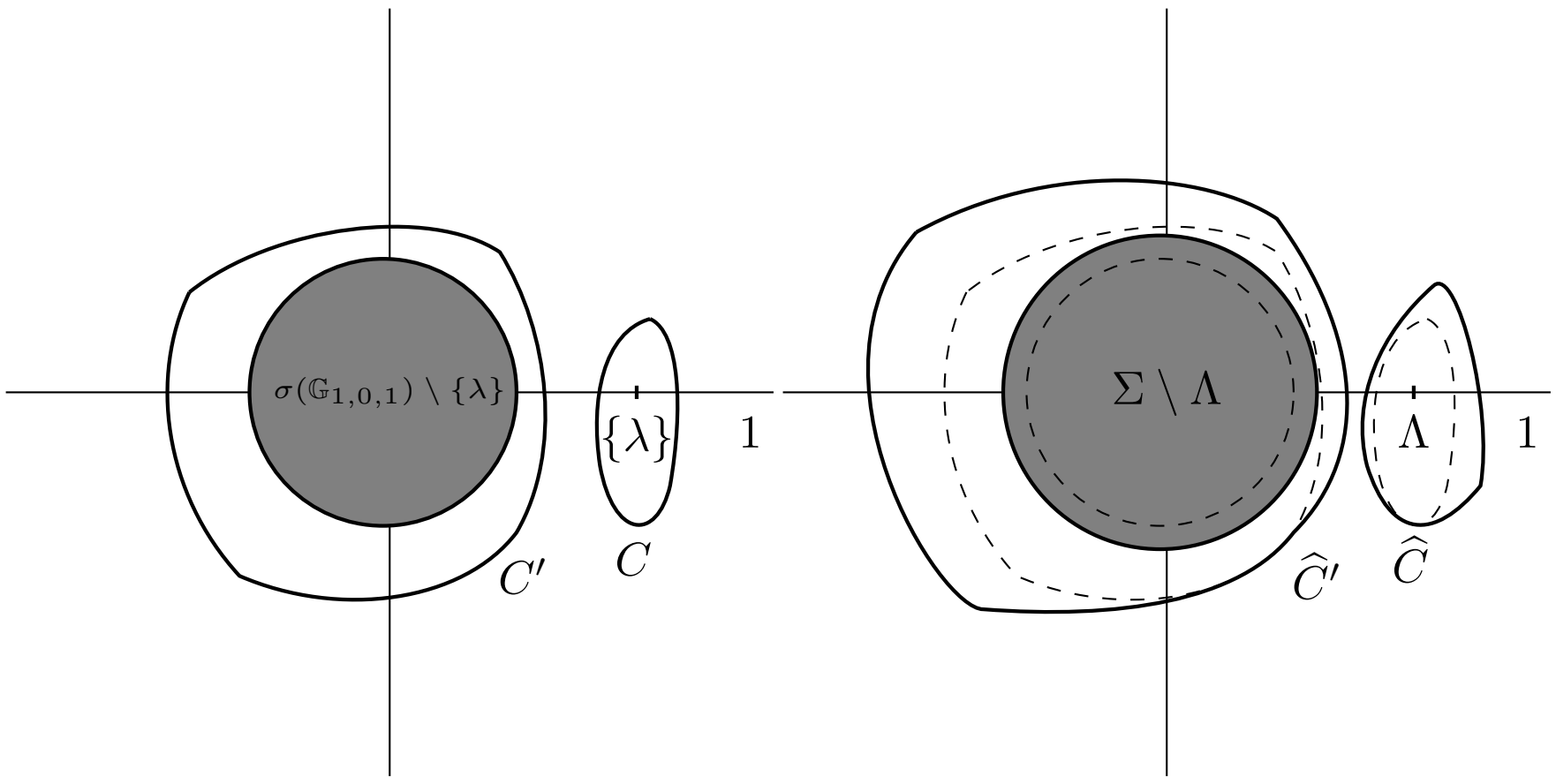

\smallskip
When $\mathbb H$ satisfies  $\cal D(\lambda, \mathbb P, \mathbb Q, \rho)$,  there are two  closed  curves $C, C'$  which  lie in the resolvent set $\gamma(\mathbb H)$ for which
interiors  satisfy
$$   {\rm Int} (C) \cap {\rm Int }(C')  =\emptyset, \qquad {\rm Int}(C) \cap \sigma(T) = \{\lambda\},  \qquad {\rm Int}(C') \cap \sigma(T) \subset  \sigma (T) \setminus \{\lambda\} \, .$$
(See Figure \ref{spectrum} (on the left).

 The  projectors $\mathbb P, \mathbb Q$ of $\mathbb H$ are expressed with  integrals of the resolvent  $S_\mathbb H$ along  such curves $C, C'$ $$\mathbb P = \frac 1 {2i\pi} \int_C  {\mathbb S}_{\mathbb H}(u) du, \qquad  \mathbb Q = \frac 1 {2i\pi} \int_{C'}  {\mathbb S}_{\mathbb H}(u) du\, . $$

 \medskip  
$\bf (G)$   {\it Various Perturbations.}  

\medskip
$\bf (G1)$ {\it    Continuous perturbation}  [see Kato, \cite{Ka}, Chapter 4,  Theorem 3.16, page  212].
Consider an operator $\mathbb H\in \cal A$  which satisfies  $\cal D(\lambda, \mathbb P, \mathbb Q, \rho)$.    Then there exists $\delta >0$ for which any operator   $\mathbb L\in \cal A$  with  $\|\mathbb L- \mathbb H\| \le \delta$ satisfies a property  $\cal D(\lambda(\mathbb L),  \mathbb P_{\mathbb L}, \mathbb Q_{\mathbb L}, \rho(\mathbb L))$, where the parameters  satisfy
$$ |\lambda(\mathbb L) -\lambda|  \le \delta, \quad \|\mathbb P_{\mathbb L} -\mathbb P\| \le \delta,  \quad  \|\mathbb Q_{\mathbb L} -\mathbb Q\|  \le \delta,\quad \|\mathbb R_{\mathbb L} -\mathbb R\|= O(\delta)  \, .$$
 
 \medskip
$\bf (G2)$ {\it Analytic perturbation. }[see Kato, \cite{Ka} Chapter  7, Theorem 1.8, page 370].  Consider an operator $\mathbb H_{t, s}\in \cal A$,  analytic with respect to $(t, s)$ at $(0, 1)$ for which $\mathbb H_{0, 1}$  fulfills  $\cal D(\lambda, \mathbb P, \mathbb Q, \rho)$. Then, there exist a bidisk $ \cal T \times \cal S$ of center $(0, 1)$, and  analytic maps in $\cal T \times \cal S$
$$ (t, s) \mapsto \lambda(t, s), \ \     (t, s) \mapsto \mathbb P_{t, s}, \ \  (t, s) \mapsto \mathbb R_{t,  s} \, ,  \hbox{
with } \lambda(0, 1) = \lambda, \ \ \mathbb P_{0, 1} =\mathbb P,  \ \  \mathbb R_{0,  1} = \mathbb R \, , $$
\vskip 0.1 cm
\centerline{ for which $\mathbb H_{t, s}$ satisfies
$\cal D(\lambda(t, s), \mathbb P_{t, s}, \mathbb Q_{t, s}, \rho(t, s))\, . $}

\medskip
$\bf (H)$
{\it Uniform convergence  
and analyticity. }  Consider a family $\mathbb H_{v, t, s}$ of operators  in $\cal A$ for which
\begin{itemize}
\item [$(i)$] $ (t, s) \mapsto \mathbb H_{v, t, s}$ is analytic  on the bidisk $\cal T \times \cal S$  of center $(0, 1)$.
\item[$(ii)$]  $v \mapsto \mathbb H_{v, t, s}
$ is continuous as $v \to 1^-$.
\item[$(iii)$] The sequence $\mathbb H_{v, t, s}$  converges towards $\mathbb H_{1, t, s}$ as $v \to 1^-$ uniformly on $\overline{ \cal T} \times \overline {\cal S}$.
\end{itemize}  Then, as $v \to 1^-$, and for any integers $(k, \ell)$
$$ \lim_{v \to 1^-}  \Big[ \partial_t^k \, \partial_s^\ell \, {\mathbb H }_{v, t, s}\Big]_{(0, 1)} =
 \Big[ \partial_t^k \, \partial_s^\ell \, {\mathbb H }_{1, t, s}\Big]_{(0, 1)} .$$

 \subsection{Various perturbations of the operator $\mathbb G_{1, 0, 1}$.}\label{firstgoodclass}
  
\medskip
We wish to prove that there is a neighborhood of $(1, 0, 1)$ where  the operator $\mathbb G_{v, t, s}$    is a perturbation of $\mathbb G_{1, 0, 1}$. We perform successive perturbations of the operator $\mathbb G_{1, 0, 1}$ with three main steps.

\smallskip    When the  system $\cal B$ belongs to the Good Class (see Definition \ref{def:goodclass}), it is proven in   \cite{CeVa} that   the operator   ${\mathbb G}_{1, 0, 1}$   fulfills Property $\cal D(1, \mathbb P, \mathbb Q, \rho)$.  This is recalled
           in Item$(ii)$ of Proposition \ref{GvsProp}.
       These properties are (easily) extended, with analytic perturbation, to a neighborhood $\cal T \times \cal S$ of  $(t, s) = (0, 1)$,   to those of  the  operator $\mathbb G_{1, t, s}$. This is described in Proposition \ref{GvsProp}.
    
    \smallskip      
   In a second step, using continuous perturbation of $\mathbb G_{1,  0, 1} $ as $v \to 1^-$, we deduce  in Proposition \ref{prop:perturbation} dominant spectral properties of $\mathbb G_{v, 0, 1}$ as $v \to 1^-$. In a third step, done in Proposition \ref{vts},  we perform a mixed perturbation  of $ \mathbb G_{1, 0,  1}$, as $(v, t, s)$ belongs to a neighborhood $[v_0, 1] \times{\cal T} \times {\cal  S}$ --continuous perturbation with respect to $v$, analytic  perturbation with respect to $(t, s)$--.  Then $\mathbb G_{v, t, s}$ admit dominant spectral properties  that are shown to be  uniformly related to those of $\mathbb G_{1, t, s}$ on $\cal T \times \cal S$ as $v \to 1^-$. It is now possible to relate the projectors  $\mathbb P_{1, t, s}$ and $ \mathbb P_{v, t, s}$ (at one hand), and also $\mathbb R_{1, t, s}$ and $ \mathbb R_{v, t, s}$ (on the other hand), together with their derivatives.

\subsection {The operator $\mathbb G_{1, t, s}$}

The following proposition provides a proof for  Theorem~\ref{theo:goodclass}$(b)$.

 \begin{proposition} \label{GvsProp}
     Consider   a $\cal {IRV}$ system, and  a complex pair $(t,  s) $  with
$\Im s >s_0$, where $s_0$ is the  convergence   abscissa of the Dirichlet series $\Delta(s)$.
The following holds:

\begin{itemize}  

\item[$(i)$]  The operator ${\mathbb G}_{1, t,  s}$    belongs to $\cal A$.

\item[$(ii)$] The operator   $\mathbb G_{1, 0, 1}$ has  a dominant eigenvalue  equal to 1, separated from  the rest of the spectrum by a spectral gap.
 The  dominant   eigenvector  $\Psi$ for which   $\Psi (0, 1) = 1$ has its diagonal map $\psi$ which is the density of the measure $\nu$ invariant by the jump map $\widehat T$.   The projector ${\mathbb P}$  satisfies
 \begin{equation} \label{part} {\mathbb P}[F] (x, y) = I[F]  \, \Psi(x, y) \, ,
 \quad \hbox{with}  \quad  I[F] =  \int_{\cal I}\, F(t, t) dt  \, .
 \end{equation}
 
 \item[$(iii)$] There exists a complex  bidisk $ \mathcal{T}\times \cal S $ of center $(0, 1)$  and analytic maps
 $$(t, s) \mapsto \lambda(1, t, s) , \quad  (t, s) \mapsto {\mathbb P}_{1, t, s}, \qquad \hbox{with}\quad \lambda(1, 0, 1) = 1, \quad {\mathbb P}_{1, 0, 1} = {\mathbb P}$$
  for  which
   the operator $\mathbb G_{1, t,s}$   fulfills on $\cal T \times \cal S$,
   \vskip0.1 cm \centerline{ Property  $\cal D(\lambda(1, t, s), \mathbb P_{1, t, s}, \mathbb R_{1, t, s}, \rho(t, s))$.}
   \vskip 0.1 cm

\item[$(iv)$] Entropy. The system $\cal B$ admits an entropy  with respect to  the invariant measure $\nu$ that satisfies
$$
  \cal E_\nu(\cal B) =-  \frac {d}{ds}  \lambda(1, 0, s){ \big|}_{s = 1}.
   $$

\end{itemize}

\end{proposition}

\begin{proof} {\it Items $(i)$ and $(ii)$} The proofs  are done in \cite{CeVa}.

\medskip
{\it Item  $(iii)$} The map $(t, s) \mapsto \mathbb G_{1, t, s}$ is analytic  at $(0, 1)$ and we perform analytic perturbation  at $ (1, 0, 1)$.

\medskip
{\it Item  $(iv)$}.    We begin with  the expression of the information function of the jump system $\cal B$, given in Lemma \ref{pws} $(c)$. It  involves the   derivatives  $s \mapsto (d/ds) ({\mathbb G}^k_{1, 0, s})|_{s= 1}$ of the transfer operator ${\mathbb G}_{1, 0, s}$ of the system  $\cal B$   and the density  $\phi$  of the measure $\mu$.      As $\cal B$  belongs to the Good Class, its transfer  operator ${\mathbb G}_{1, 0, s}$ satisfies,  on a  neighborhood of $s =1$,  Property $\cal D(\lambda(1,0, s), \mathbb P_{1,0, s}, \mathbb Q_{1,0, s}, \rho(1,0, s)) $. All the  involved spectral objects  depend analytically on  $s$ on a neighborhood of  $s=1$, and the following   decomposition holds on this neighborhood, 
\begin{align*}    {\mathbb G}_{1, 0, s}^k[S^s[\phi]](0, 1) & = \lambda(1, 0, s)^k \, {\mathbb P}_{ 1, 0, s}  [S^s[\phi]] (0, 1) + {\mathbb Q}_{1,0,s}^{k}[S^s[\phi]](0,1)\,.
\end{align*}
From items  $(ii)$ and $(iii)$ of this proposition,  the map  $ s\mapsto {\mathbb Q}_{1,0,s}^k[S^s[\phi]](0,1)$ is analytic, and the  bound holds, for any $\rho>\rho(1,0,s)$,  uniformly on a neighborhood of $s=1$, 
 \vskip 0.1 cm \centerline { 
  $ \|{\mathbb Q}_{1,0,s}^k[S^s[\phi]]\|_{1}=O(\rho^k)$   as $k\to \infty$ .  }
\vskip 0.1 cm
Its derivative is  then also $O(\rho^k)$ uniformly on $s$. 
Now,   Lemma~\ref{pws}(c) entails the estimate
 $$   \E_\mu[Y_k] =  - k \ {\mathbb P_{1, 0, 1}}[S[\phi]]\ \frac {d}{ds} \lambda(1, 0, s)|_{s = 1} +\frac {d}{ds} {\mathbb P}_{1, 0, s}[S^s[\phi]]|_{s = 1}+O(\rho^k)\,.  $$
The second term does not depend on $k$, and is $O(1)$.
 Furthermore,   with Item $(ii)$,  the equality  $ {\mathbb P}_{1, 0, 1}[S[\phi]] (0, 1)= \Psi (0, 1) \int_{\cal I}\phi(t) dt = 1 $. This
  entails the estimate 
  $$  \lim_{k \to \infty }\frac 1 k   \E_\mu[Y_k]  = -  
 \frac {d}{ds}  \lambda(1, 0, s){ \big|}_{s = 1} \, , $$
for any  measure $\mu$  with a strictly positive density of class ${\cal C}^1$. This equality holds in particular for the invariant measure $\nu$ of the jump system. With Section   \ref{moments}, this   proves  the equality    
\[
\cal E_\nu(\cal B) =   \lim_{k\to\infty}\frac{1}{k}\E_\nu[Y_k] =-  \frac {d}{ds}  \lambda(1, 0, s){ \big|}_{s = 1}  . \]
  \end{proof}

\subsection{The operator $\mathbb G_{v, 0, 1}$}

 \begin{proposition}
 {\rm [Perturbation  of the quasi-inverse as $v \to 1^-$]}  \label{prop:perturbation}
 For  a $\cal {IRV}$ system, and its weighted transfer operator $\mathbb{G}_{v , 0, 1}$, the following holds :

\begin{itemize}

\smallskip
\item[$(i)$] For   a   function  $F$  of class ${\cal C}^1({\cal I}^2)$, we set
 $I [F]   =
\int_{\cal I} F(u, u)  du $ and consider the dominant eigenfunction  $\Psi$ of $\mathbb G_{1, 0, 1}$ with $I[\Psi] = 1$.  \\
When $I[F]$ is non zero, the  following estimate   holds  for the quasi-inverse,
$$ (I-{\mathbb G}_{v, 0, 1})^{-1} [F]    \sim_{v \to 1^-} \frac {\lambda (v, 0, 1)}  {1-\lambda( v, 0, 1)} I[F]
\,  \Psi \, .$$

\smallskip
\item[$(ii)$ ]  The  following estimate  relates the dominant eigenvalue $\lambda(v,0,  1)$ of $\mathbb G_{v, 0, 1}$  and  the generating function  $Q_\nu(v)$ of the waiting time   (with respect to the invariant measure $\nu$ of the jump system)
  \begin{equation} \label {DD2}      {1- \lambda( v, 0, 1)}\sim (1-v) Q_\nu(v)  \quad (v \to 1^-).
 \end{equation}

 \end{itemize}
  \end{proposition}
  
  \begin{proof}

\medskip
{\sl Item $(i)$} We use  Abel's Continuity Theorem on Banach spaces that we apply
 to the operators $ G(v) = \mathbb G_{v, 0, 1}$.
It proves that the operator $ \mathbb {G}_{v, 0, 1}$  is a (continuous) perturbation
of $\mathbb {G}_{1, 0, 1}$ as $v \to 1^-$.

\smallskip
    Then  continuous perturbation  at $v= 1^-$,   entails the  existence of maps $v\mapsto \lambda(v, 0, 1), v \mapsto  \mathbb P_{v, 0, 1},  v \mapsto \mathbb R_{v, 0, 1}$ and the decomposition of the quasi-inverse,    \begin{equation} \label{qinvprec}
       (I-{\mathbb  G}_{v, 0, 1})^{-1} [F]  =  \frac {\lambda( v,0,  1)} {1-\lambda( v, 0, 1)} \, \mathbb P_{v, 0, 1}[F] +\mathbb R_{v, 0, 1} [F]  \, ,
             \end{equation}
    $$ \hbox {with} \lim_{v \to 1^-} \mathbb P_{v, 0, 1}[F]  =  I[F] \Psi , \qquad   \lim_{v \to 1^-} \mathbb R_{v, 0, 1}[F] =   \mathbb R_{1, 0, 1}[F] $$  
  
   \medskip
{\sl Item $(ii)$.}
  We  begin  with the  expression of Theorem~\ref {TriA},  at $(t, s) = (0, 1)$,  with a measure $\mu$  of density $\phi$    $$ \Lambda_\mu(v, 0, 1) = \sum_{n \ge 0}     {v^n} \,  q(n) \,  (I- {\mathbb G}_{v, 0, 1})^{-1} [S[\phi]] (0, q(n))\, .
   $$
  Item $(i)$
   describes the dominant  part of the quasi-inverse  
   $(I- {\mathbb G}_{v,0,  1})^{-1}[S[\phi]$ as $v \to 1^-$ and involves  $I [S[\phi] ]= \int_I \phi'(u) = 1$.
       This
     leads, with  Eqn \eqref{tjrs},  to   the  following estimate,
   \begin{equation}\label{DD}  \Lambda_\mu(v, 0, 1)\sim_{v \to 1^-}   \frac 1 {1-v}\quad \hbox{and also}\quad   \Lambda_\mu(v, 0, 1)\sim_{v \to 1^-}    \frac {\tilde D(v)} {1-\lambda(v, 0,  1)} \, ,
   \end{equation}
   \centerline {with $ \widetilde D (v) =    \sum_{n \ge 0}      {v^n} q(n)  \,  \Psi(0, q(n)), \quad \Psi \hbox{ \ defined in Item $(i)$.}$}
   \vskip 0.1 cm
    The      two estimates given   in Proposition \ref{aux} that involve various versions of the generating functions of the waiting times
    \vskip 0.2 cm
    \centerline{
    $ \widetilde D(v) \sim_{v \to 1^-}  \psi(0)\,   Q(v) , \quad Q_\nu(v) \sim_{v \to 1^-} \psi(0) Q(v)\, , $}
    \vskip 0.1 cm
     entail   the  estimate  
    \vskip 0.1 cm
    \centerline{ $\tilde D(v) \sim_{v \to 1^-} Q_\nu(v)$, }  and  end the proof of Item $(ii)$.
     \end{proof}

\subsection{The operator $\mathbb G_{v, t, s}$}  
  We  study the  general operator $\mathbb G_{v, t, s} $ defined in  \eqref{formalgvs}.    
  
 \begin{proposition} \label{vts}
  For  a  $\cal {IRV}$ system, a real $0\le v \le 1$, and two complex numbers  
$( t, s) $   with  $\Im s >s_0$, where $s_0$ is the  convergence   abscissa of the Dirichlet series $\Delta(s)$, consider  the transfer operator $\mathbb{G}_{v , t, s}$, its  component operators  $ \mathbb G^{[m]}_{1, t, s}$ defined in \eqref{mGs} and the tail operators  $
   \mathbb G^{[> k]}_{1, t, s} = \sum_{m > k}  \mathbb G^{[m]}_{1, t, s}\, .$

\medskip
 Then  the following holds:    
  
  \begin{itemize}
  \item[$(i)$]  The operator ${\mathbb G}_{v,t,  s}$   belongs to $\cal A$.  It is analytic with respect to $(t, s)$ on the bidisk defined in Prop. \ref{GvsProp} $(iii)$ and it decomposes   on the neighborhood $[v_0, 1[\times \cal T \times \cal S$, for any $v_0<1$  as
\begin{equation} \label{v-1}
     \mathbb G_{v, t, s}-  \mathbb G_{1, t, s} = (1-v)  \mathbb G_{1, t, s} +(1-v) \sum_{k \ge 1}   v^k  \mathbb G^{[>k]}_{1, t, s}\, .
    \end{equation}
    
    \item[$(ii)$] On the  neighborhood $[v_0, 1[\times \cal T \times \cal S$, there exists a constant $A_1$ for which
the estimate holds:  
\vskip 0.1 cm
\centerline{  $ \|  \mathbb G_{v, t, s}-  \mathbb G_{1, t, s} \| \le A_1  ( 1- \lambda(v, 0, 1))^{1/2}$, }
\noindent
\vskip 0.1 cm
and  $\mathbb G_{v, t, s}$ converges to  $\mathbb G_{1, t, s}$ (when $v \to 1^-$) uniformy on $  \cal T \times \cal S$.  
  
  \medskip
    \item[$(iii)$]  
    The three spectral objects of $\mathbb G_{v, t, s}$, -- $\lambda(v, t, s)$,  ${\mathbb P}_{ v, t, s} $  and   ${\mathbb  Q}_{ v, t, s}$--    together with  $\mathbb R_{v, t, s}$--
are  analytic on $\mathcal{T}\times \mathcal{S}$ and continuous on $[v_0, 1[$.
  When $v$ tends to $1^-$, the family  $\mathbb P_{v, t, s}$, resp., $\mathbb R_{v, t, s}$   converges uniformly on $\cal T \times \cal S$ towards  $\mathbb P_{1, t, s}$ resp.  $\mathbb R_{1, t, s}$.  
  
  \medskip  
 \item[$(iv)$] Any derivative of maps  ${\mathbb P}_{v, t, s}, {\mathbb R }_{v, t, s} $ at $(t, s) =( 0, 1)$ converges towards its analog as  $v\to  1^-$, i.e.,
 \begin{align*} \lim_{v \to 1^-}   \Big[ \partial_t^k \, \partial_s^\ell \, {\mathbb P }_{v, t, s}\Big]_{(0, 1)}
 & =
 \Big[ \partial_t^k \, \partial_s^\ell \, {\mathbb P }_{1,  t, s}\Big]_{(0, 1)},\\    \lim_{v \to 1^-}   \Big[ \partial_t^k \, \partial_s^\ell \, {\mathbb R }_{v, t, s}\Big]_{(0, 1)}
&=
 \Big[ \partial_t^k \, \partial_s^\ell \, {\mathbb R }_{1, t, s}\Big]_{(0, 1)}.
\end{align*}

\end{itemize}
 \end{proposition}
 \begin{proof}
  \ \
  
  {\it Item $(i)$}
  Abel's lemma  proves that for any $(t, s) \in \cal T \times \cal S$,
$ \mathbb G_{v, t, s} $ converges to $\mathbb G_{1, t, s}$ as $v\to 1$.
But we need a uniform convergence wrt  parameters $(t, s)$. The relation  
 $$\mathbb G_{v, t, s} = \sum_{ k \ge 1} v^k  \mathbb G^{[k]}_{1, t, s}$$
  involves  the component operators $ \mathbb G^{[k]}_{1, t, s}$ defined in \eqref{mGs}.  We use the Abel transform,  follow  the computation of Ahlfors (p 42) \cite{Ahl} that we adapt to operators,  and  obtain \eqref{v-1},  for any $1 \le v_0<1 1$, i.e.,  
 \begin{equation*}
   \mathbb G_{1, t, s}-  \mathbb G_{v, t, s}  = (1-v)  \mathbb G_{1, t, s} +(1-v) \sum_{k \ge 1}   v^k  \mathbb G^{[>k]}_{1, t, s}, \qquad \hbox{with} \quad
  \mathbb G^{[> k]}_{1, t, s} = \sum_{m > k}  \mathbb G^{[m]}_{1, t, s}\, .
  \end{equation*}
  
  \medskip
  {\it Item $(ii)$} This is the most technical part of the proof.
    We  first adapt computations made in Lemma 5.2 of \cite{CeVa}: then,   for $\tau = \Re t, \sigma= \Re s$,  the inequalities     $$\| \mathbb G^{[k]}_{v, s, t} \|\le  A_1\|\mathbb G^{[k]}_{v, \tau,  \sigma}\|_0, \quad  \| \mathbb G^{[>k]}_{v, s, t} \| \le  A_1\|\mathbb G^{[>k]}_{v, \tau,  \sigma}\|_0$$
    show  that it is sufficient to deal with the  norm $\|\cdot\|_0$ and real parameters $(\tau, \sigma)=( \Re t, \Re s)$.
   There are now  two steps:  the first one   deals with the particular pair $(t, s) = (0, 1)$, and the second  one deals with a general  real pair $(\tau, \sigma)$.

\medskip
 {\bf Step A.}  For $(t, s) = (0, 1)$,  we  first consider   a density $\phi$ of class ${\cal C}^1$, the measure $\mu$  of density $\phi$ and the associated function $S[\phi]$ defined in \eqref{S} (for which $\|S[\phi]\|_0 = 1$).  Relation  \eqref{genmu}  entails
   $$    \mu[W >k]
   =  \mathbb G^{[>k]}_{1, 0,  1}[S[\phi]](0, 1) ,
   \qquad   \mathbb G_{1, 0, 1}[S[\phi]](0, 1) = 1 \, , $$
 and  we obtain
    $$ \left( \mathbb G_{1, 0, 1}-\mathbb G_{v, 0, 1}\right)  [S[\phi]] (0, 1)    = (1-v)   +(1-v) \sum_{k\ge 1} v^k \mu[W>k]=(1-v)  + (1-v) Q_\mu(v) \, , $$
   where $Q_\mu(v)$ is the generating function  of the tail $[W>k]$ (with respect to measure $\mu$).    Now, with
   Relation \eqref{DD2},   the estimate holds, that involves the dominant eigenvalue $\lambda(v, 0, 1)$  of $\mathbb G_{v, 0, 1}$, and the diagonal $\psi$ of the eigenfunction $\Psi = \Psi_{1, 0, 0}$,
   $$  Q_\mu(v)  \sim_{v \to 1^-} \frac{\phi(0)} {\psi(0)}\left[ \frac {1- \lambda( v, 0, 1)}{1-v}\right] \, . $$ As the expectation of the waiting time is infinite, this entails that  $(1-v) = o (1-\lambda(v, 0, 1))$ as $v \to 1^-$ and finally  proves  
   \begin{equation} \label{Sphi}
   \| ( \mathbb G_{1, 0, 1}-\mathbb G_{v, 0, 1}) [S[\phi] \|_0 =  \left| \mathbb G_{1, 0, 1}-\mathbb G_{v, 0, 1}  [S[\phi]]\right|(0, 1)\sim_{v \to 1^-}
   \frac{ \phi(0)}{\psi (0)} (1- \lambda(v, 0, 1)\, . \end{equation}
 
 \medskip  
 Consider  now a function $F \in {\cal C}^1({\cal I}^2) $. It  satisfies $|F|  \le \|F\|_0 \cdot {\bf 1}$  and the operator  $\mathbb G_{1, 0, 1}-  \mathbb G_{v, 0, 1}$ is positive, then:  
    \[
|(\mathbb G_{1, 0, 1}-  \mathbb G_{v, 0, 1})[|F|]|\le \|F\|_0\|\cdot |(\mathbb G_{1, 0, 1}-  \mathbb G_{v, 0, 1})[{\bf 1}]|\, .
\]
As the equality $S[\bf 1] = {\bf 1}$ holds,    we use   \eqref{Sphi}, 
\[
|(\mathbb G_{1, 0, 1}-  \mathbb G_{v, 0, 1} ) [{\bf 1}]| \le \frac { 1- \lambda(v, 0, 1)}{\psi(0)}\, , 
\]
 and  we finally obtain  the final result of Step $A$, 
 \begin{equation} \label{finA}
  \| ( \mathbb G_{1, 0, 1}-\mathbb G_{v, 0, 1}) [F] \|_0 \sim_{v \to 1^-}
   \frac{ \phi(0)}{\psi (0)} (1- \lambda(v, 0, 1)\, \|F\|_0\, . \end{equation}

    \medskip
 {\bf Step B. }  
  Now,  we relate  a  general real pair $(\tau, \sigma)$  to  the pair $(1, 0)$ with   the  Cauchy-Schwartz inequality, as it is done in Lemma 1 of \cite{BaVa}: 
 \begin{equation} \label{E1} 
      \mathbb G^{[>k]}_{1, \tau, \sigma}[|F|] \le  \left( \mathbb G^{[>k]}_{1,  0, 1}[|F|]\right)^{1/2} \times  \left(\mathbb G^{[>k]}_{1,   2 \tau, 2\sigma-1}[|F|]\right) ^{1/2}\, .
      \end{equation}
    For the second factor,  we use a weaker inequality 
   $$ \mathbb G^{[>k]}_{1, 2 \tau,  2\sigma-1 }[|F|]  \le   \mathbb G_{1,  2 \tau ,2 \sigma -1}[|F| ]\, .$$
  Furthermore, we use   perturbation  of $\mathbb G_{1, t, s}$ near $(1, 0, 1)$:  for $( \tau, \sigma)$ close enough to $(0, 1)$, it is the same for $(2 \tau, 2\sigma-1)$ and the operator $  \mathbb G_{1,  2 \tau ,2 \sigma -1}$
    is bounded. 
  Then,  with \eqref{E1}, the inequality holds  \begin{equation} \label{E2}  \mathbb G^{[>k]}_{1,  \tau, \sigma}[|F|] \le  (A_3 \|F\|_0)^{1/2}  \  \left(\mathbb G^{[>k]}_{1,  0, 1}[|F|] \right)^{1/2} \, , \hbox{\ \ for some constant $A_3$, } \end{equation}
  and entails \begin{equation} \label{E3}  
  \sum_k v^k  \mathbb G^{[>k]}_{1,  \tau, \sigma}[|F|]   \le (A_3 \|F\|)^{1/2} \  \left( \sum_ k v^k   \left(\mathbb G^{[>k]}_{1,  0, 1}[|F|] \right)^{1/2} \right)\, .
  \end{equation}  Using again  the Cauchy-Schwartz inequality, we obtain 
  \begin{equation} \label{E4}
  \left[ \sum v^k  \left( \mathbb G^{[>k]}_{1,  0, 1}[|F|]\right)^{1/2}\right] \le\left[\sum v^k  \,   \mathbb G^{[>k]}_{1,  0, 1}[|F|]\right] ^{1/2}  \times \left(  \frac 1 {1-v}\right)^{1/2} \, .\end{equation}
  With \eqref{E3} and \eqref{E4}, we have 
  \begin{equation} \label{E5}
(1-v) \left( \sum_k v^k  \mathbb G^{[>k]}_{1,  \tau, \sigma}[|F|] \right)  \le (A_3 \|F\|)^{1/2} \ \left[ \sum v^k\mathbb G^{[>k]}_{1,  0, 1}[|F|]\right] ^{1/2}  \times  (1-v)^{1/2} \, .
  \end{equation}
 Now, with \eqref{v-1},  the equality holds 
 \begin{equation} \label{E6} 
  ( \mathbb G_{1, \tau, \sigma}-  \mathbb G_{v,  \tau, \sigma}) [|F|] \sim_{v \to 1^-} (A_3 \|F\|)^{1/2}  \times  (1-v)^{1/2} 
  \left(\sum v^k    \mathbb G^{[>k]}_{1,  0, 1}[|F|]\right) ^{1/2} , \end{equation}
 and, using \eqref{finA} that deals with Step A,   we obtain: 
 $$ ( \mathbb G_{1, \tau, \sigma}-  \mathbb G_{v,  \tau, \sigma}) [|F|] \le  A_1\,  \|F\| \,  (1- \lambda(v, 0, 1))^{1/2}\, ,  $$ and the final bound of Item  $(ii)$ holds.

\medskip 
{\it Item $(iii)$}  We first prove that  there exists a neighborhood $(v, t, s)$  of $(1, 0, 1)$  for which the operator $\mathbb G_{v, t, s}$ is a perturbation of $\mathbb G_{1, 0, 1}$;

 For any $\delta>0$, there exists a bidisk $\cal T_1\times \cal S_1$ of center $(0, 1)$  
 for which  the two conditions hold, 
 $$\|\mathbb G_{1, 0, 1} - \mathbb G_{1, \tau, \sigma}\|< \delta/2, \quad  \hbox{  for $(\tau, \sigma) \in \cal T_1 \times  \cal S_1$}\, .$$ 
For any $\delta>0$, there exists  a neighborhood  $[v_0, 1[ \times \cal T_2 \times \cal S_2$  for which
$$\|\mathbb G_{1, \tau, \sigma} - \mathbb G_{v, \tau, \sigma}\|< \delta/2 \qquad \hbox{ for $(\tau, \sigma) \in \cal T_2 \times  \cal S_2$} .$$

Then,   for any $\delta>0$, there exists a neighborhood $[v_0, 1[ \times \cal T \times \cal S$ for which : 
\begin{equation} \label{xx}
 \|\mathbb G_{1, 0, 1} - \mathbb G_{v, \tau, \sigma}\|< \delta \qquad \hbox{   for $(v, \tau, \sigma) \in [v_0, 1[\times \cal T \times  \cal S$. }\end{equation}

 In particular, we consider the bound  $\delta$ (associated with the possible perturbation of  the operator $\mathbb G_{1, t, s}$).  Then, on  the neighborhhod $[v_0, 1[ \times \cal T\times \cal S$ previously associated with  $\delta$,  perturbation results then prove the existence of dominant spectral objects for $\mathbb G_{v, t, s}$, 
  namely,  a dominant eigenvalue $\lambda(v, t,  s)$, a dominant  projector $\mathbb P_{v, t, s}$ and  the second projector $\mathbb Q_{v, t, s}$.

\medskip
We now study  $\mathbb P_{v, t, s}$ and $\mathbb R_{v, t, s}$ on the neighborhood  ${\cal W} =[v_0, 1[ \times \overline {\cal T} \times \overline {\cal S}$  where $\cal T$ and $\cal S$ are defined in the beginning of Item $(iii)$.
Denote  by $\mathbb S_{v, t, s}$  the  resolvent map of $\mathbb G_{v, t, s}$,  by $\gamma_{v, t, s}$  its resolvent set,  
and let
$$\Gamma= \bigcap_{(v, t, s) \in \cal W}\gamma_{v, t, s},\qquad  \Lambda = \bigcup_{(v, t, s) \in \cal W} \{ \lambda(v, t, s)\},  \qquad \Sigma = \bigcup_{(v, t, s) \in \cal W}\sigma(\mathbb G_{v, t, s})\, .$$

In fact, Fig. \ref{spectrum} (on the right)    is a perturbation of Fig. \ref{spectrum}  (on the left) when  
$(v, t, s) $ belongs to $\cal W$. We have copied  in Figure 1 (on the right)  (dotted points) the curves $C$ and $C'$ that come  from Figure 1 (on the left).  

Due to the existence of a spectral gap  for $\mathbb G_{1, 0, 1}$  and perturbation phenomenon  of $\mathbb G_{1, 0, 1}$ around $(v, t, s) = (1, 0, 1)$,  there exist two   {\it closed} curves $\widehat C, \widehat C'$ which lie in the intersection $\Gamma$  for which
$$
{\rm Int}(\widehat C) \cap \Sigma\subset  \Lambda,  \qquad {\rm Int}(\widehat C') \cap \Sigma \subset  \Sigma\setminus \Lambda\, .$$

\medskip
Using these two curves $\widehat C$ and $\widehat C'$,     the projectors $\mathbb P_{v, t, s}$ and $\mathbb Q_{v, t, s}$  are  written  as
 $$ {\mathbb P}_{v, t, s}  = \frac 1 {2 i \pi} \int_{\widehat C}  \mathbb S_{v, t, s}(u) \, d u\, , \quad {\mathbb Q}_{v, t, s}  = \frac 1 {2 i \pi} \int_{\widehat C' } \mathbb S_{v, t, s}(u) \, d u\, ,$$
and  the differences satisfy
\begin{small}
 $$ {\mathbb P}_{v, t, s}- \mathbb P_{1, t, s} =  \frac 1 {2 i \pi} \int_{\widehat C} \left [ \mathbb S_{v, t, s}(u) -\mathbb S_{1, t, s}(u)\right] \, d u, $$
 $$ {\mathbb Q}_{v, t, s}- \mathbb Q_{1, t, s} =  \frac 1 {2 i \pi} \int_{\widehat C'} \left [ \mathbb S_{v, t, s}(u) -\mathbb S_{1, t, s}(u)\right] \, d u\ .$$
 \end{small}
 With resolvents properties, and
 Item $(ii)$ of this proposition,    
 the sequence of resolvents  $ \mathbb S_{v, t, s}(u)$
 is convergent  (as $v\to 1^-$) uniformly  on $\overline{\cal T}\times \overline {\cal S} \times C\times C'$ towards $\mathbb S_{1, t, s}(u)$.
  Then,  the sequences $\mathbb P_{v, t, s}, \mathbb Q_{v, t, s}$  are convergent  (as $v\to 1^-$) uniformly  on $\overline {\cal T}\times \overline{\cal S}$ towards $\mathbb P_{1, t, s}$,  resp. $\mathbb Q_{1, t, s}$.
  
   The analog property also holds for  the operator $\mathbb R_{v, t, s}$.

\medskip
{\it  Item $(iv)$}
 This is a direct application of Property {\bf (H)} in  Section \ref{propfunc}   that relates uniform convergence  of operators with convergence of their  derivatives.
 \end{proof}

 \section{Proof of the main theorem on generating functions}\label{sec:proof}

 This section is devoted to the proof of our main theorem, that is recalled just below. It uses the   previous Section, with all the tools of dynamical analysis and functional analysis. We begin to describe the main strategy that is common in the proof of  the three items of  Theorem~\ref{theo:gf}. Then, with the spectral decomposition of the jump operator, we split the study into two parts : the principal parts and the remainder parts. Finally,  we exhibit the dominant terms inside the principal parts.  

\begin{thm:gf}{\rm [Generating functions $N_\mu^{\langle \ell\rangle}  (v)$,   $X_\mu^{\langle \ell\rangle}  (v)$ and  $S_\mu^{\langle \ell\rangle}  (v)$]} Let $(\cal I, T, \mu)$ be a $\cal{IRV}(\gamma)$ dynamical system. The following estimates hold:
$$(1-v) N_\mu^{\langle \ell\rangle}(v)\underset{v \to 1^-}{\sim} \ell !  \left[ \frac {1} { (1-v)  Q_\nu( v)}\right]^\ell, \quad
                (1-v) X_\mu^{\langle \ell \rangle}(v)\underset{v \to 1^-}{\sim}\ell ! \left[ \frac {  \cal E_\nu({\cal B})}  { (1-v)  Q_\nu( v)} \right]$$
$$                (1-v) S_\mu^{\langle \ell\rangle}(v)\underset{v \to 1^-}{\sim}\left({\cal E}_\nu(\cal B) \right)^\ell$$
\end{thm:gf}

\subsection{General principles   in the study}
We recall   the expressions of the two trivariate generating functions  described in Theorem \ref{TriA},
\begin{equation*}
\left\{
\begin{array}{rcl}
  \Lambda_\mu(v, t, s)  &=&    \sum_{n \ge 0}  v^n \, q(n)^s \,  (I-e^t{\mathbb G}_{v, s})^{-1} [S^s[\phi]] \,  (0, q(n)) \, , \\
  \widehat \Lambda_\mu(v, t, s) &=&
   \sum_{n \ge 0}  v^n \, q(n)^s \,  e^t{\mathbb G}_{v, s} \, (I-e^t{\mathbb G}_{v, s})^{-1} [S^s[\phi]] \,  (0, q(n)) \, .
\end{array}\right.
 \end{equation*}
and  introduce the two quasi--inverses,
\begin{equation} \label{defH}
{\mathbb H}_{v, t, s} =(I-e^t{\mathbb  G}_{v, s})^{-1},  \quad\widehat{\mathbb H}_{v, t, s} =e^t{\mathbb G}_{v, s}(I-e^t{\mathbb  G}_{v, s})^{-1}\, .
\end{equation}
so that
\begin{equation}\label{lambdamus}
\left\{
\begin{array}{rcl}
  \Lambda_\mu(v, t, s)  &=&    \sum_{n \ge 0}  v^n \, q(n)^s \, {\mathbb H}_{v,t,s} [S^s[\phi]] \,  (0, q(n)),\\
\widehat \Lambda_\mu(v, t, s) &=&
   \sum_{n \ge 0}  v^n \, q(n)^s \, \widehat{\mathbb H}_{v,t,s} [S^s[\phi]] \,  (0, q(n)) \, .
\end{array}\right.
 \end{equation}
 
  \smallskip
 \paragraph{\bf Derivation operators  and integration operators}
The  three generating functions of interest are then expressed as follows,
\begin{equation}\label{NXS}
\left\{
\begin{array}{rcl}
N_\mu^{\langle \ell\rangle} (v) &=&\partial_t^\ell \  [\Lambda_\mu(v,t,s)]|_{s = 1,t = 0}\\
X_\mu^{\langle \ell \rangle} (v)&=&(-1) ^\ell\partial_s^\ell\ [\Lambda_\mu (v,t,s)]|_{s = 1, t= 0}\\
S_\mu^{\langle \ell\rangle}  (v) &= &\partial_{s}^{\ell}  \circ I_{t}^{\ell}  \, [\widehat \Lambda_\mu(v, t, s)]|_{s = 1, t= 0},
\end{array}\right.
\end{equation}
and  involve three operators,   the derivation  $\partial_t$ with respect to the variable $t$, the derivation  $\partial_s$ with respect to  the variable $s$ and
  the integration $I_t$ with respect to the variable $t$. Remark that the operators $I_t$ and $\partial _s$ commute.
 
 \medskip
   \paragraph{\bf Spectral decompositions}
 Due to the previous Section, and, in particular Item$(iii)$ of Proposition \ref{v-1},   the spectral decomposition of ${\mathbb  G}_{v, t, s}$  holds, and entails  the  spectral decomposition  of ${\mathbb H}_{v, t, s}$,   \begin{equation}\label{qinvbis}
 {\mathbb H}_{v, t, s} [S^s[\phi]]=  F(v, t, s) \   {\mathbb  P}_{v, s} [S^s[\phi] ]+{\mathbb R}_{v, t, s}  [S^s[\phi]] \, ,  \end{equation}
  $$  
\hbox {with}  \quad F(v, t, s) =    \frac {1} {1-e^t \lambda( v, s)}, \qquad {\mathbb R}_{v, t, s}  =  (I-e^t{\mathbb Q}_{ v, s})^{-1} \, .$$
together with the spectral decomposition  of $I_t^\ell[\widehat  {\mathbb H}_{v, t, s}]$,  
 \begin{equation}\label{qinvter}
I_t^\ell[\widehat  {\mathbb H}_{v, t, s}] [S^s[\phi]]=
I_t^\ell[ \widehat  F](v, t, s)] \   {\mathbb  P}_{v, s} [S^s[\phi]]+I_t^\ell[\widehat {\mathbb R}_{v, t, s}]  [S^s[\phi] ]\end{equation}
$$   \hbox {with} \quad \widehat F(v, t, s) =    \frac {e^t\lambda(v, s)} {1-e^t \lambda( v, s)}, \qquad \widehat {\mathbb R}_{v, t, s}  =   e^t{\mathbb Q}_{ v, s} ( I-e^t{\mathbb Q}_{ v, s})^{-1} \, .$$

The  spectral decompositions  \eqref{qinvbis}  \eqref{qinvter}    split  the expressions of  Eqn \eqref{lambdamus}  into  four   parts   \begin{itemize}
 \item [--] the remainder part that   involves  ${\mathbb R}_{v, t, s}[S^s[\phi] ]$ or $\widehat {\mathbb R}_{v, t, s}[S^s[\phi]]$,  
  \item[--] the principal  part that involves ${\mathbb P}_{v, s}[S^s[\phi]]$
 \item[--] the $Q$-part that involves the series $Q(v, s) = \sum_n v^n q(n)^s$
 \item [--] finally the $F$-part associated with the eigenvalues $\lambda(v, t, s)$.  
 \end{itemize}
 
\smallskip  
Thanks  to Prop \ref{v-1} Item $(iv)$, the derivatives of  the first two types (remainder parts and principal parts) remain regular when $v\to 1^-$, The derivatives of  $Q$-terms become singular when $v \to 1^-$  thanks  to Proposition  \ref{SeqSV} and exhibit  terms of order $O(1/(1-v))$, as $v \to 1^-$. As we  will see,   the derivatives of the $F$-terms  will bring singularities of higher order and will be studied in a  separate way.
\medskip

In the following, $\partial$ will denote $\partial_s$ or $\partial_t$.

 \medskip
\paragraph{\bf  Derivatives of remainder parts. }
For $v_0 <1$, the derivatives of the remainder parts  are written as linear combinations,   for $0\le m\le \ell$,  
\begin{equation}\label{R1R2}
\left\{
\begin{array}{rcl}
\left[\sum{v_0^n}  \partial^{\ell -m} q(n)^s\right]  \partial ^m [ {\mathbb R}_{v_0, t, s} [S^s[\phi]](0, q(n))\, ,  \\
\left[\sum{v_0^n}  \partial_s^{\ell -m} q(n)^s\right]  \partial_s ^m [I_t^\ell [{\mathbb R}_{v_0, t, s}] [S^s[\phi]](0, q(n))\, . \\
  \end{array} \right.
\end{equation}

For $v_0 <1$, the quasi-inverses $(t, s) \mapsto {\mathbb R}_{v_0,t,s}$ and $(t, s) \mapsto I_t^\ell[\widehat {\mathbb R}_{v_0,t,s}]$\footnote{The study of the quasi--inverse $I_t^\ell[\widehat {\mathbb R}_{v, t, s}]$  is done in Section \ref{third} where it is proved that this quasi-inverse is a polylogarithm.}  are  analytic   at $(t, s) = (0, 1)$  and the function $s \mapsto S^s[\phi] $ is analytic at $s = 1$.  
When  $v_0 \to  1$, using Item $(iv)$ of Proposition \ref{vts},   the  functions defined by the  rightmost terms of Eqn~\eqref{R1R2} belong to  the space ${\cal C}^1 ({\cal I}^2)$, and  their norm
        $\|\cdot\|$ is bounded  at $(t, s) = ( 0, 1)$ by a constant $K_{m}$.   This  is the same for the values of these functions at points $(0, q(n))$.  Let $K(\ell) := \max K_m$ for $m \le \ell$.
  The  norms of the
  remainder terms are  then bounded by   \[
  K(\ell) \left \Vert    \partial^{\ell-m} Q(v, s) \big|_{s = 1}\right \Vert \, ,
\]
   which are, with  Proposition  \ref{SeqSV},  of order   $o( 1/(1-v) ))$  
  at $ s = 1$ when $v\to 1^-$.
 
  \medskip
\paragraph {\bf  Derivatives of principal  parts}
Using again the Leibniz formula,
we write the principal parts in the expressions \eqref{lambdamus}  as linear combinations of terms,  with $0 \le p \le m \le \ell$,  that involve  the function
 $\Pi_{v}^{(s)}  =   {\mathbb P}_{v, s} [S^s[\phi]]\, ,  \ $
 and are written as
    \begin{equation}\label{A2B2}
\left\{
\begin{array}{rcl}
 \partial^{m-p} [ F](v, t, s)&\cdot &
  \left(\sum{v^n}  \partial^{\ell -m} q(n)^s  \cdot \partial ^p \Pi_{v}^{(s)} (0, q(n))\right) \, , \\
  \partial^{m-p} [ I_t^\ell[\widehat F](v, t, s)&\cdot&
  \left(\sum{v^n}  \partial^{\ell -m} q(n)^s  \cdot \partial ^p \Pi_{v}^{(s)} (0, q(n))   \right) \, .\\
  \end{array} \right.
\end{equation}
Remark that the factor on the right is the same in the two studies.

We now let $v_0 \to 1^-$. With  Item $(iv)$ of Proposition \ref{vts}, the rightmost functions   $\partial^p \Pi_v^{(1)}$ belong to  ${\cal C}^1 ({\cal I}^2)$, and  their norms
        $\|\cdot\|$  are bounded by a constant $B_{p}$.    This  is the same for the values of these functions at points $(0, q(n))$.    Let $B(\ell) = \max B_p$. Then, as $v \to 1^-$, the norms of the  terms on the right  of Eqn  \eqref{A2B2}  are  bounded   by
$$ B(\ell ) \left \Vert  \partial^{\ell -m} Q(v, s) \big|_{s = 1}\right \Vert. $$   With  Proposition  \ref{SeqSV},  each  of the previous derivatives  is   of order   $o( 1/(1-v) ))$ as $(v \to 1^-)$.

  \subsection{Dominant terms for the first two generating functions}
  Amongst all the terms described in Eqn \eqref{A2B2} and \eqref{R1R2},  we have to determine the dominant ones.  The end of the analysis  depends on the case (first or second generating function, at one hand, the third generating function on the other hand)

   \medskip
   \paragraph {\bf Successive derivatives of the function $F$}
   The behaviour of the  successive derivatives of function $F$ is described in the following Lemma, the proof of which is straightforward.
     \begin{lemma} \label{FF}  The estimates hold
    $$ \partial_t ^\ell [F](v, 0, 1)
= {\ell !} \,  F(v, 0, 1)^{\ell+1}, \qquad  
   \partial_s ^\ell [F](v, 0, 1)
 = {\ell !} \, ({\cal E}_\nu ({\cal B}))^\ell  \,  F(v, 0, 1)^{\ell +1} $$
 $$ \hbox{with} \quad  F(v, 0, 1) =  \frac 1 { 1- \lambda(v, 1)}, \qquad  {\cal E}_\nu ({\cal B})) =- \lambda'(1)\, .$$
 \end{lemma}

   \paragraph{\bfseries Dominant terms.}
Consider the  term  obtained in the principal part (first line of  Eqn \eqref{A2B2}),   and  found when $m-p$ is maximal, that means   $m-p = \ell$, and thus $m = \ell $ and $p = 0$. This term is  
   \begin{equation}\label{Pi11}
  \partial^{\ell} [ F](v, 0, 1)  \sum v^n q(n)  \Pi_{1}(1)[S[\phi]] (0, q(n) ) =\partial^{\ell} [ F](v, 0, 1)\sum   v^n q(n) \Psi(0, q(n)) \, .\end{equation}
   With Proposition \ref{aux}$(ii)$,   Proposition  \ref{prop:perturbation}$(c)$, and Lemma \ref{FF}, this term is equivalent when $v$ tends to $1^-$ to
\[
        K_{\ell}F(v,0,1)^{\ell+1}Q_\nu(v)\underset{v\to 1^-}{\sim}K_{\ell}Q_\nu(v)\left[ \frac {1} { (1-v)  Q_\nu( v)}\right]^\ell,
\]
with $K_{\ell}=\, \ell !$ for the first generating function and $K_{\ell}=\, \ell ! {\cal E}_\nu ({\cal B}))$ for the second one.

\smallskip
 This term obtained  for $m= \ell$ is indeed dominant, because
 
 --  any  remainder term is  $o(1/(1-v)) $,
 
 --  the other principal terms  (obtained  when $p \not = 0$)  are  of order $F(v,0,1)^p\cdot  o(1/(1-v)) = o(F(v, 0, 1)^\ell)$ with $p<\ell$.

\smallskip
This ends the proof for the first two generating functions,

\subsection {Dominant terms for the third generating function} \label{third}
For the third generating function, we deal  with the ``hat'' operator together with the integral operator $I_t$.
The ``composition'' of the two operators will lead us to  polylogarithms, as we will now see:

\medskip
\paragraph {\bf Polylogarithms}
The polylogarithms ${\rm Li}_k$ of order $k\ge 0$ are defined as series,
\begin{equation} \label{polylog}
        \text{Li}_k(x)=\sum_{n\geq 1}\frac{x^n}{n^k}, \quad (k \ge 2) \qquad \text{Li}_1(x)=\log(1-x), \qquad   \text{Li}_0(x) = \frac{x}{1-x}\, .
\end{equation} For $k \ge 2$, the function  $\text{Li}_k(x) $  is  a  convergent series  for $x \le 1$,  but the functions ${\rm Li}_0$ and ${\rm Li}_1$
are   only defined for $0 \le x<1$, and singular at $x = 1$. The derivatives of polylogarithms satisfy, for $k\ge 1$,
\begin{equation}\label{eq:derivpolylog}
  x\partial_x\text{Li}_k(x)=\text{Li}_{k-1}(x).
\end{equation}

 The function and the operator  which appear in the  spectral decomposition \eqref{qinvter}  are
\begin{equation} \label{F}
        \widehat F(v,t,s)=  \frac {e^t\lambda(v, s)} {1-e^t \lambda( v, s)} = \text{Li}_0(e^t\lambda(v,s)),  \qquad  \widehat {\mathbb R}_{v, t, s} = {\rm Li}_0 [e^t {\mathbb Q}_{v, s}] \, .
        \end{equation}
 As the operator $e^t {\mathbb Q}_{v_0,  s} $ has a spectral radius strictly less than 1, the second expression  is well defined at $(t, s) = (0, 1)$  for any $v_0 \le 1$.\\        
 
The following equality, that is deduced from \eqref{eq:derivpolylog},
        \vskip 0.1 cm \centerline{
$I_t({\rm Li}_i) (e^t u)={\rm Li}_{i+1}(e^t u)$,  \quad  \hbox{for $e^t u <1, $}}
\vskip 0.1 cm
entails the  relation, for $v_0 \le 1$
$$I_t ^\ell [\widehat F](v, t, s) = {\rm Li}_{\ell}(e^t\lambda(v,s)), \qquad I_t^\ell  [\widehat{\mathbb R}_{v, s}] = {\rm Li}_\ell (e^t {\mathbb Q}_{v,  s} )\, .  $$
As, for any $v_0 \le 1$,  the operator $e^t {\mathbb Q}_{v_0,  s} $ has a spectral radius strictly less than 1,
  the second  expression  defines,   for any $\ell \ge 0$ and $v_0 \le 1$, an analytic  operator   at $(t, s) = (0, 1)$.
  
\medskip
   The following result describes the behaviour  of the   derivatives of $I_t^\ell[\widehat F_{v, t, s}]$ with respect to $s$.
 
\begin{proposition}\label{polog} For a triple $(v, t, s)$ that satisfies $v<1$, $e^t \lambda(v, s)<1$ and for an integer $m$ that satisfies $m \le \ell$, the following holds,
\[
        \partial_s^m  [{\rm Li}_\ell] (e^t \lambda(v, s))){\Big |}_{(t=0)}\sim_{v\to 1^-}
          (\cal E_\nu({\cal B}))^m  \ {\rm Li}_{\ell-m}(\lambda(v, s)) \, .
        \]
\end{proposition}
\begin{proof} Clear with the expression \eqref{eq:derivpolylog} of the derivatives of polylogarithms, together   with the  expression of the entropy as a derivative.
\end{proof}

\medskip
\paragraph{\bf Dominant terms in the third generating function.}
   We then focus on the principal part,    written  in the second line of \eqref{A2B2}, and now re-written in terms of polylogarithms,  
\begin{equation} \label {princbis}  ({\cal E}(\cal B))^m {\rm Li}_{\ell-m+p}(e^t \lambda(v, s)) \,  \, \left[\sum{v^n}  \partial_s^{\ell -m} q(n)^s   \cdot
  \partial_s^p \Pi_{v_0}( s)  (0,  q(n))\right] \, ,
  \end{equation}
 and   there are  three cases, according to  the value of $\ell-(m-p)$.

\medskip
{ $(a)$} {\bf Case $\ell-(m-p) = 0$}. This entails $m= \ell$ and $p= 0$. For $(t, s) =  (0,  1)$ and $v \to 1^-$, we use  the two estimates
$$ \widehat F(v, 0, 1) \underset{v \to 1^-}{\sim} ({\cal E}(\cal B))^\ell \,
\frac {\lambda(v,1 ) }{1- \lambda(v , 1)}, \qquad     \left[    \sum v^n q(n)  \Pi_{1, 1} (0, q(n) \right] \underset{v \to 1^-}{\sim} Q_\nu(v)\, , $$ and, using again  Proposition  \ref{prop:perturbation}$(c)$,  the corresponding term in Eqn \eqref{princbis}  is equivalent to    
  $ { {\cal E}(\cal B)^\ell } \cdot [1/ (1-v)]$ as $v \to 1^-$. Notice that this term dominates the remainder part (second line of \eqref{R1R2}). We shall prove that this term also dominates the other terms in the principal part.

\medskip
$(b)$ {\bf Case  $ \ell-(m-p) \ge 2. $ } Using the analyticity of the function $s \mapsto \Pi_{1}^{(s)}$  at $ s = 1$, the corresponding terms in   Eqn \eqref{princbis} behaves at $s = 1$ and for $v \to 1^-$  as
\begin{equation*} \label{caseb}
 C_p \ ({\cal E}(\cal B))^m \, \text{Li}_{\ell-(m-p)}\, (\lambda(v, 1)) \  \partial_s^{\ell- m}[Q(v, s){\big |}_{ s= 1}\, ,
\end{equation*}
for some constant $C_p$.

When $\ell-(m-p)\geq 2$, then  the polylogarithm ${\rm Li}_{\ell-(m-p)}(x)$ defines a convergent series  for $x \le 1$, and Lemma \ref{aux} proves the estimate
\[
 \partial_s^{\ell -m}[Q(v, s){\big |}_{ s= 1} =o\left(\frac{1}{1-v}\right), \qquad (v\to 1^-)\, ,
 \]
 so that  the  corresponding terms are  negligible with respect to the  term of  case $(a)$.

\medskip
 $(c)$ {\bf Case $\ell-(m-p)= 1$.} This gives rise to   two possible pairs $(m, p) = (\ell, 1)$  and $(m, p)= (\ell-1, 0)$. For $v_0 <1$ and  using the analyticity of the function $s \mapsto \Pi_{v_0}(s)$,  at $s = 1$,
   the two corresponding terms  in Eqn \eqref{princbis} involve  two series,  the series $Q(v)$ and the derivative,
 $$H(v) = \partial_s Q(v, s) {\Big|}_{s = 1}  =   \sum_n v^n \, q(n)\log q(n)$$ and  the sum of these two terms  are written, for some constants $A, B$  as
 $$   \log\left[(1- \lambda(v, 1))\right]  \Big [A  H(v) +B Q (v)\Big] = \log \left[(1-v)  Q_\nu (v)) \right]  \Big [A  H(v) +B Q (v)\Big] \, . $$
   This term  is negligible with respect to the  term of  case $(a)$   when
\begin{equation} \label{HQ}
(1-v)Q(v)\log[(1-v)Q_\nu(v)], \quad   \hbox{and}  \qquad   (1-v)H(v)\log[(1-v)Q_\nu(v)]
\end{equation} tend to 0 as $v \to 1^-$.

\smallskip
We  think that condition \eqref{HQ} is not  true generally speaking.    

\smallskip However, it is true   for a $\cal{IRV} $ system  where   the functions $Q$ and $H$ are described in  Theorem  \ref{theo:waitingRV-Q}.  This result  shows that $(1-v) Q(v), (1-v) H(v) $ are slowly varying,  together with
$ \log [(1-v) Q_\mu (v)]$. This entails  Eqn \eqref {HQ}.
 
\medskip
This proves that the dominant term  for the third generating function is obtained in case $(a)$. This leads to the  third estimate  stated in   Theorem   \ref{theo:gf}, and  ends the proof of Theorem \ref{theo:gf}.

 
 \section{Comparison with classical methods of Infinite ergodic Theory}\label{Comp}
In this section, our methods of proof are compared with those used in the Infinite Ergodic Theory setting. In particular, we want to highlight the fact that generating functions are only a computational tool (Laplace transform) in the Infinite Ergodic Setting, whereas in our work, like in Analytic Combinatorics generally speaking, generating functions are the ``mother''  tool.

\smallskip
\subsection {Infinite Ergodic Theory}
With a dynamical system $({\cal I},  T)$,   Infinite Ergodic Theory   deals with  ergodic sums $\Sigma_n[f]$ associated with an integrable function $f$ and written as
\begin{equation} \label{Sigma}
 \Sigma_n[f](x) =  f(x) + f(Tx) + \cdots +f(T^{n-1}(x)) \, ;
 \end{equation}  it  mainly studies the   convergence in law  of  normalized versions of $\Sigma_n[f]$  as $n \to \infty$. Darling-Kac theorems   provide sufficient conditions  on the Perron-Frobenius $\mathbf L$    of the system
 that would entail  such a convergence.

\smallskip  The  Perron-Frobenius operator of the system coincides with the tangent version of  the operator $\mathbb L_s $  introduced  in  Eqn [ref{L}. At $s =1$   it is denoted  as $\bf L$   (density transformer) that associates with a  function $f \in {\cal L^1}(\mu)$ the function
$${\bf L} [f] = a' \cdot ( f \circ a) \,  +\,  b' \cdot (f\circ b) \, .$$
When the integral $\int_{\cal I}{\bf L} f(t)  dt$  is  infinite, we are led to the framework of Infinite Ergodic Theory, and,  
  we follow  here the book ``Infinite Ergodic Theory of numbers'' of Marc Kesseböhmer, Sara Munday,
and Bernd Otto Stratmann \cite{KMS} and the article \cite{TZ06}.

\subsection{Pointwise dual ergodicity,  Darling-Kac sets and Mittag-Leffler distribution}  We recall  these notions  that  both deal with the   the  Perron-Frobenius operator $\bf L$ of the system.
 \smallskip
 \begin{definition}
  Assume that the system
$({\cal I}, \mu, T)$  is  ergodic, conservative, measure-preserving,  
and  consider the  Perron-Frobenius operator $\bf L$ of the system.

\smallskip
{\rm [Pointwise dual-ergodicity]}  The system is pointwise dual-ergodic if there is a sequence $(r_n)$ such that the sequence
 $$ \frac 1 {r_n}\
\sum_{k= 0} ^{n-1} {\bf L}^k [f] \ \  \hbox{converges (as $n \to \infty$),  $\mu$-almost everywhere  to} \ \ \mu(f), \quad \forall  f \in L^1(\mu)\, .$$

\smallskip
{\rm [Darling-Kac set] } A set $A$ is   a Darling-Kac  set  for $T$ if there is a sequence $(r_n)$ such that the sequence
$$\frac 1 {r_n} \sum_{k= 0} ^{n-1}  {\bf L}^k [1_A] \to \mu(A), \qquad \hbox{uniformly ({\rm mod} $\mu$) on  $A$} \, .$$
Uniform convergence (mod $\mu$) on  a set $A$ means uniform convergence on a set $A_0$ such
that the symmetric difference $A_0\Delta A$ has $\mu$-measure zero.
 \end{definition}

\medskip  
  The following proposition relates the  previous two notions, and provides a sufficient condition for  pointwise dual-ergodicity:
  
    \begin{proposition} \label{PDEDK}    Consider  a binary system  
$({\cal I},  \mu, T)$ ergodic, conservative mea\-sure-preserving,  and denote by $J$  the interval that produces ones.

$(a)$  
  if the   jump map (relative to  $ J$) is $\psi$-
 mixing, then $J$  is a Darling–Kac set.
 
 $(b)$ if  there is  a Darling-Kac  set for $T$,  then $T$ is   pointwise-dual ergodic.
 
  \end{proposition}
  \begin{proof}
The proof of Item $(a)$ is  found in   \cite{KMS}, Proposition 4.3.5. The proof of Item $(b)$ is found in  
\cite{KMS}  Proposition 4.3.3.
\end{proof}

\medskip
We now state the Darling--Kac Theorem, in a version that is dedicated to $\cal{IRV}$ systems.  
  
 \begin{theorem} {\rm [Darling--Kac Theorem--$\cal{IRV}$ version]}\label{DKIRV} If  the jump map (the induced system relative to the interval $ J$ which produces ones) is $\psi--$
 mixing  and the sequence $(r_n)$  is regularly varying of parameter $\alpha$, then
 the distribution of  $(1/r_n) {\Sigma_n[f] } $ converges   to the Mittag-Leffler distribution ${\cal M}(\alpha)$ of parameter $\alpha$.
 \end{theorem}
 \begin{proof}
  See  \cite{TZ06}, Proposition  \ref{PDEDK}.  \end{proof}

   \subsection{Two points of view.}  In the  study of  the  limit distribution of   a (normalized) ergodic sum in the case of an $\cal {IRV}$ system,  one can  consider the jump system,  
 and there are two possibilities:
 \begin{itemize}
 \item[$(a)$] if   the jump system is  $\psi$--mixing, one can use the Darling-Kac framework (Theorem  \ref{DKIRV})
\item[$(b)$] if the jump system is of Good Class, one can  use, as in the present paper,  perturbation theory of transfer operators.
 \end{itemize}

\medskip
 The hypotheses for the two points of view are in fact very close.
 The transfer operators of the  $\cal{IRV}$ systems,  when acting on $\cal{C}^1({\cal I}^2)$,   belong to the Good Class, and they  admit a spectral gap. They are thus $\psi$-mixing  with an exponential rate, and Theorem \ref{DKIRV} may be applied.

 \subsection{ A more precise comparison between our first three steps and the proof  of Aaronson, Thaler, Zweimüller \cite{TZ06}}

 We now compare  the  steps (1), (2), (3)   of the introduction with the proof  of Theorem  \ref{DKIRV} made in   \cite{TZ06}.
 
 \medskip
  {\it  Summary of our first three steps.} The {\it ``mother"} generating function is the series $\Lambda_\mu$.  It gives rise (with integrals and derivatives) to the sequences $N_k$ and $S_k$. As the jump system is of Good Class, the mother series admit asymptotic expansions that are transferred to $N_k$ and $S_k$.  The study of  the three variables $N_k, X_k, S_k$ is  exactly of the same vein.
 
 \medskip {\it Summary of the work  \cite{TZ06}.} The interval  $J$   denotes the interval which produces ones.  and  the waiting time  is denoted by $W$. \\  
The authors {\it directly deal} with the variable
$N_k$
 ``number of ones'',
they dissect trajectories of points in the reference interval $J$  with respect to  their
first return to $J$, and   consider the sequence of intervals  $ J_\ell  := \cal J \cap [W= \ell]$.
  They obtain a recursion formula which, on each $J_\ell$,
 writes  $N_k$ in terms of $N_{k-\ell } \circ T^\ell $,
  $$ N_k  = 1 + N_{k-\ell} \circ T^\ell  \quad  \hbox{on  $J_\ell,  \quad  \ell \in [1..k] $ } \qquad  N_k = 0 \quad  \hbox{on $J_k$}\, . $$
   This  automatically gives corresponding formulae for the   all the variables $N_k$.  

 \smallskip
 As these  formulae are convolution-like, the authors  then  deal  with
Laplace transforms [generating functions],  that turn them into product form.  {\it The generating functions appear  there as a computational tool, and not as the main actor}.  The implicit recursive relations
for the Laplace transforms of the moments  of $N_k$ involve the functions   expressed with the  Perron-Frobenius
 $\bf L$, namely   the functions
 ${\bf L}^k[{\bf 1}_{J_\ell} ]$.

\smallskip  
  Hypotheses on $\bf L$ together with regular variation now enables  them to derive explicit
asymptotic recursions for the  Laplace transforms, however with respect to different measure $\mu$ and $\mu_J$:
they express the moments of the variables $N_k$
w.r.t. the  probability measure $\mu$  in terms  of their  lower-order moments w.r.t. a different
measure $\mu_J$ defined as
$\mu_J(X) = \mu(J) ^{-1}  \mu (X \cap J)$.   However,  this  problem will be resolved by means of an important  principle,  
 the equivalent moments principle.
 
 \smallskip This  finally provides a proper asymptotic recursion formula for the transforms of the
moments of $N_k$  w.r.t.  this particular  measure $\mu_J$.   The authors  complete the proofs with asymptotic analysis, and they obtain, as $v \to 1^-$ the asymptotic estimate,
 $$ N_k^{\langle \ell \rangle} (v) = \frac 1 {1-v} O\left(\frac 1 {(v-1)  Q_\nu(v)}\right)^\ell \, , $$
 that is an instance of our Theorem~\ref{theo:gf}.
 
 \smallskip The study of $S_k$  made in    \cite{Z1} (Theorem 8, page 1539),  is of the same vein,  but  not in a precise way.

\bigskip
\bigskip

Ali Akhavi\\
LIPN, Universit\'e Sorbonne Paris Nord, France\\
\texttt{ali.akhavi@lipn.univ-paris13.fr}

\medskip

Eda Cesaratto\\
Universidad Nac. de Gral. Sarmiento\& CONICET, Argentina\\
\texttt{ecesaratto@campus.ungs.edu.ar}

\medskip

Frédéric Paccaut\\
LAMFA, CNRS UMR 7352, Universit\'e de Picardie Jules Verne, France\\
\texttt{frederic.paccaut@u-picardie.fr}

\medskip

Pablo Rotondo\\
LIGM CNRS UMR 8049, Universit\'e Gustave Eiffel, France\\
\texttt{pablo.rotondo@u-pem.fr}

\medskip

Brigitte Vallée\\
GREYC CNRS UMR 6072 Universit\'e  Caen Normandie, France\\
\texttt{brigitte.vallee@unicaen.fr}

\end{document}